\documentclass[preprint,12pt]{elsarticle}

\usepackage[T1]{fontenc}
\usepackage[utf8]{inputenc}
\usepackage{amsmath,amssymb,amsthm,mathtools}
\usepackage{bm}
\usepackage{booktabs}
\usepackage{multirow}
\usepackage{array}
\usepackage{graphicx}
\usepackage{subcaption}
\usepackage{algorithm}
\usepackage{float}
\usepackage[section]{placeins}
\usepackage{algpseudocode}
\usepackage{enumitem}
\usepackage{xcolor}
\usepackage{microtype}
\usepackage{url}
\usepackage{hyperref}
\hypersetup{colorlinks=true,linkcolor=blue,citecolor=blue,urlcolor=blue}

\newtheorem{theorem}{Theorem}[section]
\newtheorem{proposition}[theorem]{Proposition}
\newtheorem{lemma}[theorem]{Lemma}

\begin{document}
\begin{frontmatter}

\title{A high-order conservative semi-Lagrangian finite volume method for two-dimensional divergence-free transport}

\author[inst1]{Ao Shen\corref{cor1}}
\ead{17630768658@163.com}

\author[inst1]{Yanren Hou}
\ead{yrhou@mail.xjtu.edu.cn}

\author[inst2]{Hui Wu}
\ead{hwu@sklec.ecnu.edu.cn}

\author[inst3]{Lukun Zuo}
\ead{lkzuohd@163.com}

\cortext[cor1]{Corresponding author.}

\address[inst1]{School of Mathematics and Statistics, Xi'an Jiaotong University, Xi'an, Shaanxi 710049, China}

\address[inst2]{State Key Laboratory of Estuarine and Coastal Research, and School of Marine Sciences, East China Normal University, Shanghai 200062, China}

\address[inst3]{School of Mathematical Sciences, East China Normal University, Shanghai 200241, China}

\begin{abstract}
A high-order conservative semi-Lagrangian finite volume method for two-dimensional divergence-free transport equations is proposed in this paper. At each temporal quadrature node, characteristics through face centers are traced backward, and central weighted essentially non-oscillatory (CWENO) reconstruction is used to evaluate the solution at the characteristic feet. The Buchm\"uller--Helzel point-to-face-average conversion is used to provide high-order face-averaged fluxes without constructing the complete curved upstream cells. We show the conservation property of the fully discrete scheme and derive conditions on the approximation orders of temporal quadrature, characteristic tracing, spatial reconstruction, and point-to-face-average conversion. We examine the effect of the point-to-face-average conversion on linear stability using Fourier analysis. Numerical experiments confirm the theoretically predicted spatial and temporal orders, mass conservation, and shape preservation, and show smaller errors and lower computational cost than an existing semi-Lagrangian finite volume method under the same numerical settings. Applications to self-consistent kinetic and fluid systems further demonstrate the effectiveness of the method.
\end{abstract}


\end{frontmatter}

\section{Introduction}
\label{sec:introduction}

Semi-Lagrangian (SL) methods have been widely used to solve conservative transport equations in many areas of science and engineering, such as weather prediction \cite{StaniforthCote1991,Rancic1992}, climate modeling \cite{LinRood1996,LauritzenNairUllrich2010}, kinetic plasma simulations \cite{Sonnendrucker1999,Filbet2001,Crouseilles2010}, and incompressible fluid dynamics \cite{XiongRussoQiu2019}. SL methods combine Eulerian and Lagrangian ideas by representing the numerical solution on a fixed computational mesh and propagating information along characteristics. High-order spatial approximations can be constructed on the fixed mesh using interpolation, reconstruction, or piecewise polynomial representations, while characteristic tracing often relaxes the CFL restriction and permits larger time steps than those used by explicit Eulerian methods \cite{StaniforthCote1991,FalconeFerretti2014}.

High-order SL methods have been developed using finite difference methods \cite{QiuChristlieb2010,QiuShu2011CiCP}, finite volume methods \cite{NairMachenhauer2002,ZhengCaiQiuQiu2022}, and finite element methods, including discontinuous Galerkin formulations \cite{Pironneau1982,MortonPriestleySuli1988,Restelli2006,QiuShu2011DG,GuoNairQiu2014,CaiGuoQiu2017,RossmanithSeal2011}. Finite difference methods evolve point values and use high-order interpolation, whereas finite volume methods evolve cell averages and use high-order reconstruction. Finite element methods represent the numerical solution by continuous or discontinuous piecewise polynomials. For multidimensional problems, operator splitting is often used to reduce the transport equation to a sequence of one-dimensional problems \cite{Strang1968,ChengKnorr1976,ChristliebGuoMortonQiu2014}. This allows existing one-dimensional SL methods to be applied successively in each coordinate direction and thus simplifies their extension to multiple dimensions, but it also introduces splitting errors. Non-splitting SL methods instead treat the multidimensional transport equation directly and avoid splitting errors. The construction of such methods needs to ensure both conservation and high-order accuracy.

A high-order conservative non-splitting semi-Lagrangian finite difference (SL-FD) method was developed by Xiong et al.~\cite{XiongRussoQiu2019}. Their method traces characteristics backward from the temporal quadrature nodes and evaluates the solution at the characteristic feet by high-order two-dimensional interpolation. Temporal quadrature combines these values into time-integrated nodal quantities. A one-dimensional weighted essentially non-oscillatory (WENO) reconstruction is then applied in each coordinate direction to obtain the interface fluxes. The method achieves high-order accuracy in both space and time for multidimensional problems, and the flux-difference form guarantees local mass conservation. Xiong et al.~also noted that finite volume (FV) methods, which evolve cell averages, are often regarded as more physically relevant and provide a natural formulation of local mass conservation. However, constructing high-order multidimensional semi-Lagrangian finite volume (SL-FV) methods presents additional difficulties. A fourth-order conservative non-splitting SL-FV-WENO method based on an upstream-cell formulation was developed by Zheng et al.~\cite{ZhengCaiQiuQiu2022}. The method reconstructs a two-dimensional cubic polynomial from cell averages and integrates it over a curved upstream cell constructed by tracing four Gauss--Legendre--Lobatto points on each Eulerian edge. It achieves fourth-order accuracy and mass conservation, allows the use of large CFL numbers, and can be combined with a positivity-preserving limiter. However, the geometric treatment of curved upstream cells increases the computational cost per time step. A fourth-order conservative non-splitting semi-Lagrangian Hermite WENO method was later developed within the same curved upstream-cell framework \cite{ZhengCaiQiuQiu2024}.

In this paper, we develop a high-order conservative SL-FV method for two-dimensional transport equations, which avoids the geometric treatment of complete curved upstream cells used by Zheng et al.~\cite{ZhengCaiQiuQiu2022,ZhengCaiQiuQiu2024}. The method starts from the finite volume update written in terms of time-averaged face fluxes. Following the temporal quadrature strategy of Xiong et al.~\cite{XiongRussoQiu2019}, the time integral of each face flux is approximated by a high-order quadrature rule. At each temporal quadrature node, the characteristic through each face center is traced back to the previous time level, and the transported quantity at the characteristic foot is evaluated by central WENO (CWENO) reconstruction \cite{CraveroPuppoSempliceVisconti2018}. After multiplication by the face velocity, the pointwise physical flux is converted into a face-averaged flux using the point-to-face-average conversion of Buchm\"uller and Helzel (B--H) \cite{BuchmullerHelzel2014}. Neighboring face-center fluxes can be reused in the B--H conversion, so only one characteristic trace is required at each face center.

Based on this construction, we prove conservation of the fully discrete scheme and derive order conditions showing how temporal quadrature, characteristic tracing, spatial reconstruction, and point-to-face-average conversion determine the overall temporal and spatial orders of accuracy. We then use Fourier analysis for constant-coefficient transport to examine how the point-to-face-average conversion affects stability and numerically compute the linear stability region of the fully discrete scheme. For two-dimensional transport problems with prescribed divergence-free velocity fields, the numerical results confirm the theoretically predicted temporal and spatial orders, mass conservation, and the shape-preserving capability of the method. A comparison with the non-splitting SL-FV-WENO method of Zheng et al.~\cite{ZhengCaiQiuQiu2022} under the same numerical settings shows that our method attains smaller errors at a lower computational cost. Finally, we apply the method to the Vlasov--Poisson system, the guiding-center Vlasov model, and the incompressible Euler equations to assess its performance for self-consistent kinetic and fluid systems.

The remainder of the paper is organized as follows. Section~\ref{sec:method} presents the construction of the high-order conservative SL-FV method, including temporal quadrature, point-to-face-average conversion, characteristic tracing, CWENO reconstruction, and the fully discrete scheme. Section~\ref{sec:analysis} studies conservation, accuracy, and fully discrete Fourier stability. Section~\ref{sec:numerics} presents numerical results for prescribed transport problems and nonlinear kinetic and fluid systems. Section~\ref{sec:conclusion} summarizes the main conclusions and outlines future work. 

\section{High-order conservative semi-Lagrangian finite volume method}
\label{sec:method}

We consider the two-dimensional conservative transport equation
\begin{equation}
 a_t+(ua)_x+(va)_y=0,
 \qquad (x,y)\in\Omega,
 \label{eq:transport}
\end{equation}
where $a$ is the transported quantity and $(u,v)$ is a prescribed velocity field. The velocity field is assumed to be sufficiently smooth and divergence free:
\begin{equation}
 u_x+v_y=0.
 \label{eq:divfree}
\end{equation}
Periodic boundary conditions are imposed unless stated otherwise. On a uniform Cartesian mesh, let
\begin{equation}
\begin{aligned}
 I_{ij}
 &=
 [x_{i-\frac12},x_{i+\frac12}]
 \times
 [y_{j-\frac12},y_{j+\frac12}],\\
 \Delta x&=x_{i+\frac12}-x_{i-\frac12},
 \qquad
 \Delta y=y_{j+\frac12}-y_{j-\frac12},
\end{aligned}
\label{eq:cell}
\end{equation}
and define the cell average of $a$ over $I_{ij}$ by
\begin{equation}
 \bar a_{ij}(t)
 =
 \frac{1}{\Delta x\Delta y}
 \int_{I_{ij}}a(x,y,t)\,dx\,dy.
 \label{eq:cell-average}
\end{equation}
We write $\bar a_{ij}^{n}=\bar a_{ij}(t^n)$. Integrating \eqref{eq:transport} over $I_{ij}\times[t^n,t^{n+1}]$ yields
\begin{equation}
\begin{aligned}
 \bar a_{ij}^{n+1}
 ={}&
 \bar a_{ij}^{n}
 -\frac{\Delta t}{\Delta x}
 \left(
 \mathcal F_{i+\frac12,j}^{n}
 -
 \mathcal F_{i-\frac12,j}^{n}
 \right)\\
 &-\frac{\Delta t}{\Delta y}
 \left(
 \mathcal G_{i,j+\frac12}^{n}
 -
 \mathcal G_{i,j-\frac12}^{n}
 \right),
\end{aligned}
\label{eq:fv-exact}
\end{equation}
where
\begin{align}
 \mathcal F_{i\pm\frac12,j}^{n}
 &=
 \frac{1}{\Delta t}
 \int_{t^n}^{t^{n+1}}
 \bar F_{i\pm\frac12,j}(t)\,dt,
 &
 \bar F_{i\pm\frac12,j}(t)
 &=
 \frac{1}{\Delta y}
 \int_{y_{j-\frac12}}^{y_{j+\frac12}}
 ua(x_{i\pm\frac12},y,t)\,dy,
 \label{eq:x-face-flux}\\
 \mathcal G_{i,j\pm\frac12}^{n}
 &=
 \frac{1}{\Delta t}
 \int_{t^n}^{t^{n+1}}
 \bar G_{i,j\pm\frac12}(t)\,dt,
 &
 \bar G_{i,j\pm\frac12}(t)
 &=
 \frac{1}{\Delta x}
 \int_{x_{i-\frac12}}^{x_{i+\frac12}}
 va(x,y_{j\pm\frac12},t)\,dx.
 \label{eq:y-face-flux}
\end{align}
Equation~\eqref{eq:fv-exact} gives the exact finite volume update. It remains to construct high-order numerical approximations to the time-averaged face fluxes $\mathcal F^n$ and $\mathcal G^n$.

\subsection{Temporal quadrature}
\label{subsec:time-quadrature}

We first discretize the time integrals in \eqref{eq:x-face-flux} and \eqref{eq:y-face-flux}. With the normalized variable $c=(t-t^n)/\Delta t$, the time-averaged face fluxes can be written as
\begin{align}
 \mathcal F_{i\pm\frac12,j}^{n}
 &=
 \int_0^1
 \bar F_{i\pm\frac12,j}(t^n+c\Delta t)\,dc,
 &
 \mathcal G_{i,j\pm\frac12}^{n}
 &=
 \int_0^1
 \bar G_{i,j\pm\frac12}(t^n+c\Delta t)\,dc.
 \label{eq:normalized-time-flux}
\end{align}

Let $c_\ell$ and $\omega_\ell$, $\ell=1,\ldots,N_q$, denote the nodes and weights of a quadrature rule on $[0,1]$, where $\sum_{\ell=1}^{N_q}\omega_\ell=1$. The corresponding quadrature nodes in $[t^n,t^{n+1}]$ are
\begin{equation}
 t^{n,\ell}=t^n+c_\ell\Delta t,
 \qquad
 \ell=1,\ldots,N_q.
 \label{eq:temporal-node}
\end{equation}
Applying the quadrature rule to \eqref{eq:normalized-time-flux} gives
\begin{align}
 \mathcal F_{i\pm\frac12,j}^{n}
 &\approx
 \sum_{\ell=1}^{N_q}
 \omega_\ell
 \bar F_{i\pm\frac12,j}(t^{n,\ell}),
 &
 \mathcal G_{i,j\pm\frac12}^{n}
 &\approx
 \sum_{\ell=1}^{N_q}
 \omega_\ell
 \bar G_{i,j\pm\frac12}(t^{n,\ell}).
 \label{eq:time-quadrature}
\end{align}

Several quadrature rules can be used in \eqref{eq:time-quadrature}, including the midpoint, trapezoidal, Simpson, and Gauss--Legendre rules. In this work, we use Gauss--Legendre quadrature, which can achieve arbitrary even-order accuracy. The $m$-point Gauss--Legendre rule, denoted by GL$m$, is exact for polynomials of degree at most $2m-1$ and therefore has order $2m$. Let $\xi_\ell$ and $\widehat\omega_\ell$, $\ell=1,\ldots,m$, be its nodes and weights on $[-1,1]$. The corresponding nodes and weights on $[0,1]$ are
\begin{equation}
 c_\ell=\frac{1+\xi_\ell}{2},
 \qquad
 \omega_\ell=\frac{\widehat\omega_\ell}{2},
 \qquad
 \ell=1,\ldots,m.
 \label{eq:glm}
\end{equation}
For example, the fourth-order GL2 rule is given by
\begin{equation}
 c_{1,2}
 =
 \frac12\mp\frac{\sqrt3}{6},
 \qquad
 \omega_1=\omega_2=\frac12.
 \label{eq:gl2}
\end{equation}

Besides determining the order of temporal integration, the quadrature rule also affects the stability of a conservative semi-Lagrangian discretization \cite{XiongRussoQiu2019}. Once the temporal quadrature is fixed, it remains to evaluate the face averages $\bar F$ and $\bar G$ at the quadrature nodes $t^{n,\ell}$.

\subsection{Approximation of face-averaged fluxes}
\label{subsec:face-average}

At each temporal quadrature node $t^{n,\ell}$, evaluation of \eqref{eq:time-quadrature} requires the face-averaged fluxes $\bar F_{i\pm\frac12,j}(t^{n,\ell})$ and $\bar G_{i,j\pm\frac12}(t^{n,\ell})$. For example, consider the following vertical face-averaged flux:
\begin{equation}
 \bar F_{i+\frac12,j}(t^{n,\ell})
 =
 \frac{1}{\Delta y}
 \int_{y_{j-\frac12}}^{y_{j+\frac12}}
 (ua)(x_{i+\frac12},y,t^{n,\ell})\,dy.
 \label{eq:vertical-face-flux-node}
\end{equation}
In the semi-Lagrangian (SL) framework, the value of $a$ at any point on this face at $t^{n,\ell}$ can be obtained by tracing the corresponding characteristic back to $t^n$. Since the velocity field is prescribed, the pointwise flux $ua$ can then be evaluated. Obtaining the required face-averaged flux in this way, however, would require tracing the entire face back to $t^n$. This is more difficult than tracing a single point because the traced face generally forms a curved segment at $t^n$. Moreover, although $a$ is constant along characteristics, the physical flux $ua$ generally is not. Therefore, averaging $ua$ along the traced face at $t^n$ does not give the required face-averaged flux at $t^{n,\ell}$. We instead approximate the face-averaged flux at $t^{n,\ell}$ using pointwise fluxes evaluated at a finite number of points on the original face. Two approaches are considered below.

The first approach is to apply the Gauss--Legendre quadrature introduced in Subsection~\ref{subsec:time-quadrature} to the face integral. At the temporal node $t^{n,\ell}$,
\begin{equation}
 \bar F_{i+\frac12,j}(t^{n,\ell})
 \approx
 \sum_{\alpha=1}^{m}
 w_\alpha
 (ua)(x_{i+\frac12},y_{j,\alpha},t^{n,\ell}),
 \label{eq:gauss-face}
\end{equation}
where $y_{j,\alpha}$ and $w_\alpha$, $\alpha=1,\ldots,m$, are the Gauss--Legendre nodes and normalized weights on $[y_{j-\frac12},y_{j+\frac12}]$. An $m$-point rule has order $2m$ and requires $m$ pointwise fluxes on each face. The horizontal face-averaged fluxes are obtained in the same way by applying the quadrature rule in the $x$ direction.

The second approach is to use the point-to-face-average conversion introduced by Buchm\"uller and Helzel (B--H) \cite{BuchmullerHelzel2014}. Consider the vertical faces along $x=x_{i+\frac12}$ at the temporal node $t^{n,\ell}$, and define
\begin{equation}
 F(y)
 =
 (ua)(x_{i+\frac12},y,t^{n,\ell}),
 \qquad
 F_j=F(y_j),
 \qquad
 \bar F_j=\bar F_{i+\frac12,j}(t^{n,\ell}).
 \label{eq:point-flux}
\end{equation}
For a sufficiently smooth flux, a Taylor expansion about $y_j$ gives
\begin{align}
 \bar F_j
 ={}&
 F_j
 +\frac{\Delta y^2}{24}\partial_y^2F(y_j)
 +\frac{\Delta y^4}{1920}\partial_y^4F(y_j)
 \nonumber\\
 &+\frac{\Delta y^6}{322560}\partial_y^6F(y_j)
 +O(\Delta y^8).
 \label{eq:point-average-taylor}
\end{align}
Only even derivatives appear because the face interval is symmetric about $y_j$. Define the centered difference operators by
\begin{equation}
 \delta_y^2F_j
 =
 F_{j-1}-2F_j+F_{j+1},
 \qquad
 \delta_y^{2m}F_j
 =
 (\delta_y^2)^mF_j.
 \label{eq:centered-difference}
\end{equation}
Using these operators, point-to-face-average conversions of arbitrary even order can be constructed. The fourth-, sixth-, and eighth-order formulas are
\begin{align}
 \mathrm{BH4}:\qquad
 \bar F_j^{(4)}
 &=
 F_j+\frac{1}{24}\delta_y^2F_j,
 \label{eq:bh4}\\
 \mathrm{BH6}:\qquad
 \bar F_j^{(6)}
 &=
 F_j+\frac{1}{24}\delta_y^2F_j
 -\frac{17}{5760}\delta_y^4F_j,
 \label{eq:bh6}\\
 \mathrm{BH8}:\qquad
 \bar F_j^{(8)}
 &=
 F_j+\frac{1}{24}\delta_y^2F_j
 -\frac{17}{5760}\delta_y^4F_j
 +\frac{367}{967680}\delta_y^6F_j.
 \label{eq:bh8}
\end{align}
For horizontal faces, the same construction is applied in the $x$ direction to the pointwise flux $va$. The B--H conversion is applied directly to the pointwise flux $ua$ or $va$, rather than separately to the velocity and the transported quantity.

Both approaches provide high-order approximations to the face-averaged fluxes, but their computational costs are different. To obtain order $2m$, direct Gauss--Legendre quadrature uses $m$ quadrature points on each face, and the characteristic through each point must be traced separately. The B--H conversion requires only one pointwise flux evaluation at each face center. The neighboring face-center values in the centered differences can be reused when the adjacent face-averaged fluxes are computed. Thus, the B--H conversion reduces the number of characteristic traces from $m$ to one per face. We therefore use the B--H conversion to approximate the face-averaged fluxes. Its order will be selected together with the other components of the discretization in Section~\ref{sec:analysis}. With this choice, it remains to trace the characteristics from the face centers at each temporal quadrature node back to $t^n$.

\subsection{Backward characteristic tracing}
\label{subsec:tracing}

At a temporal quadrature node $t^{n,\ell}$, consider the center $(x_{i+\frac12},y_j)$ of a vertical face. The characteristic foot at $t^n$ is located by solving the final-value problem
\begin{equation}
 \frac{dx}{dt}=u(x,y,t),
 \qquad
 \frac{dy}{dt}=v(x,y,t),
 \qquad
 (x,y)\big|_{t=t^{n,\ell}}
 =
 (x_{i+\frac12},y_j).
 \label{eq:characteristic}
\end{equation}
We denote the characteristic foot by
\begin{equation}
 (x^*,y^*)=(x(t^n),y(t^n)).
 \label{eq:foot}
\end{equation}
Under the divergence-free condition \eqref{eq:divfree}, equation \eqref{eq:transport} is equivalent to
\[
 a_t+u a_x+v a_y=0.
\]
The transported quantity is therefore constant along the characteristic, which gives
\begin{equation}
 a(x_{i+\frac12},y_j,t^{n,\ell})
 =
 a(x^*,y^*,t^n).
 \label{eq:char-invariance}
\end{equation}

For a prescribed velocity field, the characteristic foot can be computed using a Runge--Kutta method of the required order. Let
\begin{equation*}
\begin{aligned}
 z_{i+\frac12,j}
 &=
 (x_{i+\frac12},y_j)^{\mathsf T},
 \qquad
 w(z,t)
 =
 \bigl(u(x,y,t),v(x,y,t)\bigr)^{\mathsf T},\\
 \tau_\ell&=t^{n,\ell}-t^n=c_\ell\Delta t.
\end{aligned}
\end{equation*}
For example, the classical fourth-order Runge--Kutta method gives
\begin{align}
 k_1
 &=
 w(z_{i+\frac12,j},t^{n,\ell}),
 \nonumber\\
 k_2
 &=
 w\left(
 z_{i+\frac12,j}-\frac{\tau_\ell}{2}k_1,
 t^{n,\ell}-\frac{\tau_\ell}{2}
 \right),
 \nonumber\\
 k_3
 &=
 w\left(
 z_{i+\frac12,j}-\frac{\tau_\ell}{2}k_2,
 t^{n,\ell}-\frac{\tau_\ell}{2}
 \right),
 \nonumber\\
 k_4
 &=
 w\left(
 z_{i+\frac12,j}-\tau_\ell k_3,
 t^n
 \right),
 \nonumber\\
 z_h^*
 &=
 z_{i+\frac12,j}
 -\frac{\tau_\ell}{6}
 \left(
 k_1+2k_2+2k_3+k_4
 \right).
 \label{eq:rk4-trace}
\end{align}
Here $z_h^*=(x_h^*,y_h^*)^{\mathsf T}$ is the numerical approximation to the characteristic foot. Other Runge--Kutta methods can be used in the same manner, and the required tracing order is determined in Section~\ref{sec:analysis}. The same procedure is applied to horizontal face centers. Once the numerical characteristic foot has been computed, it remains to reconstruct $a(x_h^*,y_h^*,t^n)$ from the cell averages at $t^n$.

\subsection{Reconstruction from cell averages}
\label{subsec:reconstruction}

The finite volume solution at $t^n$ consists of cell averages, whereas characteristic tracing requires point values of $a$ at the numerical characteristic feet. A high-order reconstruction from the cell averages is therefore needed. Classical high-order spatial reconstruction methods include ENO and WENO \cite{HartenEngquistOsherChakravarthy1987,LiuOsherChan1994,JiangShu1996,Shu2009}, which are commonly used to obtain values at fixed locations on cell interfaces. In the present method, however, the characteristic feet may lie at arbitrary positions inside the cells. For a pointwise WENO reconstruction at such positions, the optimal linear weights depend on the evaluation point and may become nonpositive, which may make the nonlinear reconstruction unstable. We therefore use central WENO (CWENO) reconstruction \cite{CraveroPuppoSempliceVisconti2018}, which constructs a single polynomial in each target cell using weights that do not depend on the evaluation point.

For example, we describe the fifth-order CWENO reconstruction (CWENO5) in one dimension. Let $P_{\mathrm{opt}}$ be the degree-four polynomial satisfying
\begin{equation}
 \frac{1}{\Delta x}
 \int_{I_{i+s}}P_{\mathrm{opt}}(x)\,dx
 =
 \bar a_{i+s}^n,
 \qquad
 s=-2,\ldots,2.
 \label{eq:cweno-optimal-polynomial}
\end{equation}
We next construct three degree-two polynomials $P_1$, $P_2$, and $P_3$ from the cell averages on the following substencils:
\begin{equation}
 S_1=\{I_{i-2},I_{i-1},I_i\},
 \qquad
 S_2=\{I_{i-1},I_i,I_{i+1}\},
 \qquad
 S_3=\{I_i,I_{i+1},I_{i+2}\}.
 \label{eq:cweno-substencils}
\end{equation}
Choose fixed positive linear weights $d_0,d_1,d_2,d_3$ satisfying
\begin{equation}
 d_m>0,
 \qquad
 \sum_{m=0}^{3}d_m=1,
 \label{eq:cweno-linear-weights}
\end{equation}
and define the degree-four polynomial
\begin{equation}
 P_0
 =
 \frac{1}{d_0}
 \left(
 P_{\mathrm{opt}}
 -
 \sum_{m=1}^{3}d_mP_m
 \right).
 \label{eq:cweno-P0}
\end{equation}
By construction,
\begin{equation}
 P_{\mathrm{opt}}
 =
 \sum_{m=0}^{3}d_mP_m.
 \label{eq:cweno-optimal-decomposition}
\end{equation}

Let $\beta_m$ be the Jiang--Shu smoothness indicator associated with
$P_m$ \cite{JiangShu1996}. The nonlinear weights are defined by
\begin{equation}
 \alpha_m
 =
 \frac{d_m}
 {(\varepsilon_{\mathrm w}+\beta_m)^2},
 \qquad
 \omega_m
 =
 \frac{\alpha_m}
 {\displaystyle\sum_{k=0}^{3}\alpha_k},
 \qquad
 m=0,\ldots,3,
 \label{eq:cweno-nonlinear-weights}
\end{equation}
where $\varepsilon_{\mathrm w}$ is a small positive parameter. In the numerical experiments, we use $(d_0,d_1,d_2,d_3)=(1/2,1/6,1/6,1/6)$ and set $\varepsilon_{\mathrm w}=1/N$, where $N$ is the number of cells in each direction. The CWENO5 reconstruction polynomial is
\begin{equation}
 P_{\mathrm{CWENO5}}(x)
 =
 \sum_{m=0}^{3}\omega_mP_m(x).
 \label{eq:cweno-polynomial}
\end{equation}
In smooth regions, the nonlinear weights approach the linear weights and the reconstruction recovers the fifth-order accuracy of $P_{\mathrm{opt}}$. Near a discontinuity, the nonlinear weights reduce the contributions from polynomials associated with less smooth substencils to suppress spurious oscillations. Higher-order CWENO reconstructions can be constructed in the same manner using larger stencils. In two dimensions, we apply the CWENO reconstruction successively in the $x$ and $y$ directions.

\subsection{Fully discrete scheme}
\label{subsec:fully-discrete}

We now combine the preceding steps. At each temporal quadrature node $t^{n,\ell}$, the characteristics through the vertical and horizontal face centers are traced back to $t^n$. The CWENO reconstruction is then evaluated at the characteristic feet to obtain the point values of $a$. These values are multiplied by the face velocities to form the pointwise fluxes $F_{i+\frac12,j}^{n,\ell}$ and $G_{i,j+\frac12}^{n,\ell}$. The B--H conversion in the transverse direction converts these pointwise fluxes into the face-averaged fluxes $\bar F_{i+\frac12,j}^{n,\ell}$ and $\bar G_{i,j+\frac12}^{n,\ell}$. The temporal quadrature rule then gives the numerical time-averaged face fluxes
\begin{equation}
 \widehat F_{i+\frac12,j}^{n}
 =
 \sum_{\ell=1}^{N_q}
 \omega_\ell
 \bar F_{i+\frac12,j}^{n,\ell},
 \qquad
 \widehat G_{i,j+\frac12}^{n}
 =
 \sum_{\ell=1}^{N_q}
 \omega_\ell
 \bar G_{i,j+\frac12}^{n,\ell}.
 \label{eq:time-averaged-num-flux}
\end{equation}
The same numerical flux appears with opposite signs in the updates of the two cells adjacent to each face. The fully discrete scheme is then
\begin{equation}
\begin{aligned}
 \bar a_{ij}^{n+1}
 ={}&
 \bar a_{ij}^{n}
 -\frac{\Delta t}{\Delta x}
 \left(
 \widehat F_{i+\frac12,j}^{n}
 -
 \widehat F_{i-\frac12,j}^{n}
 \right)\\
 &-\frac{\Delta t}{\Delta y}
 \left(
 \widehat G_{i,j+\frac12}^{n}
 -
 \widehat G_{i,j-\frac12}^{n}
 \right).
\end{aligned}
\label{eq:fully-discrete}
\end{equation}
One time step of the method is summarized below.

\begin{algorithm}[H]
\caption{One time step of the conservative SL-FV method}
\label{alg:general}
\begin{algorithmic}[1]
\State Compute the face-averaged fluxes at the temporal quadrature nodes:
\Statex \hspace{\algorithmicindent}(1) Construct the CWENO polynomials from $\{\bar a_{ij}^{n}\}$.
\Statex \hspace{\algorithmicindent}(2) For each $\ell=1,\ldots,N_q$, trace the characteristics from the vertical and horizontal face centers at $t^{n,\ell}$ back to $t^n$.
\Statex \hspace{\algorithmicindent}(3) Evaluate the CWENO reconstruction at the corresponding characteristic feet and form the pointwise fluxes $F^{n,\ell}$ and $G^{n,\ell}$.
\Statex \hspace{\algorithmicindent}(4) Apply the B--H conversion to obtain the face-averaged fluxes $\bar F^{n,\ell}$ and $\bar G^{n,\ell}$.
\State Compute $\widehat F^n$ and $\widehat G^n$ using \eqref{eq:time-averaged-num-flux}.
\State Update the cell averages using \eqref{eq:fully-discrete}.
\end{algorithmic}
\end{algorithm}

\section{Conservation, accuracy, and Fourier stability}
\label{sec:analysis}

This section studies three properties of the proposed method. First, we show that the fully discrete finite volume scheme is conservative. Next, the overall temporal and spatial orders are derived from the orders of temporal quadrature, point-to-face-average conversion, characteristic tracing, and spatial reconstruction. Finally, for constant-coefficient transport, Fourier analysis is used to study the effect of the B--H conversion on the linear stability of the fully discrete scheme.

\subsection{Conservation}
\label{subsec:conservation}

\begin{proposition}[Conservation]
\label{prop:conservation}
The fully discrete scheme \eqref{eq:fully-discrete} is locally conservative. Under periodic or zero-flux boundary conditions, the discrete total mass is conserved:
\begin{equation}
 \sum_{i,j}\bar a_{ij}^{n+1}\Delta x\Delta y
 =
 \sum_{i,j}\bar a_{ij}^{n}\Delta x\Delta y.
 \label{eq:mass-conservation}
\end{equation}
\end{proposition}

\begin{proof}
On each interior face, the numerical flux appears with opposite signs in the updates of the two adjacent cells, and the scheme is therefore locally conservative. Multiplying \eqref{eq:fully-discrete} by $\Delta x\Delta y$ and summing over all cells, the interior fluxes cancel in pairs. The boundary fluxes either cancel under periodic boundary conditions or vanish under zero-flux boundary conditions, which gives \eqref{eq:mass-conservation}. This calculation also shows that conservation is independent of the choices of temporal quadrature, characteristic tracing, spatial reconstruction, and point-to-face-average conversion.
\end{proof}

\subsection{Accuracy analysis}
\label{subsec:accuracy}

The fully discrete scheme involves four approximation steps: temporal quadrature, point-to-face-average conversion, characteristic tracing, and spatial reconstruction, with respective orders $p_Q$, $p_A$, $p_C$, and $p_R$. Let $h=\max(\Delta x,\Delta y)$, and assume that $a$, $u$, and $v$ are sufficiently smooth in space and time.

Let $D_{ij}^{n+1}$ denote the local truncation error, defined as the difference between the exact cell average at $t^{n+1}$ and the value obtained by applying one step of the scheme to the exact cell averages at $t^n$. To estimate $D_{ij}^{n+1}$, each of the four approximation steps is considered separately, with the other three treated as exact. Their respective contributions to the local truncation error are denoted by $D_Q$, $D_A$, $D_C$, and $D_R$. The coefficients in the error estimates below are assumed to be sufficiently smooth in space and time.

\begin{lemma}[Contributions to the local truncation error]
\label{lem:component-errors}
Under the preceding assumptions, the four approximation steps contribute to the local truncation error according to
\begin{align}
 D_Q
 &=
 O(\Delta t^{p_Q+1}),
 &
 D_A
 &=
 O(\Delta t\,h^{p_A}),
 \nonumber\\
 D_C
 &=
 O(\Delta t^{p_C+2}),
 &
 D_R
 &=
 O(\Delta t\,h^{p_R}).
 \label{eq:component-defects}
\end{align}
\end{lemma}

\begin{proof}
We first consider temporal quadrature. At a vertical face, an order-$p_Q$ quadrature rule gives
\begin{align}
 &\frac{1}{\Delta t}
 \int_{t^n}^{t^{n+1}}
 \bar F_{i+\frac12,j}(t)\,dt
 -
 \sum_{\ell=1}^{N_q}
 \omega_\ell
 \bar F_{i+\frac12,j}(t^{n,\ell})
 \nonumber\\
 &\qquad
 =
 \Delta t^{p_Q}
 C_Q(x_{i+\frac12},y_j,t^n)
 +
 O(\Delta t^{p_Q+1}).
 \label{eq:quad-order}
\end{align}
The smoothness of $C_Q$ gives
\begin{equation}
 C_Q(x_{i+\frac12},y_j,t^n)
 -
 C_Q(x_{i-\frac12},y_j,t^n)
 =
 O(\Delta x).
 \label{eq:quadrature-error-difference}
\end{equation}
Hence, the difference between the temporal quadrature errors at the two vertical faces is $O(\Delta t^{p_Q}\Delta x)$. After multiplication by $\Delta t/\Delta x$ in \eqref{eq:fully-discrete}, its contribution to the local truncation error is $O(\Delta t^{p_Q+1})$. The same estimate holds for the horizontal faces, and therefore
\begin{equation}
 D_Q
 =
 O(\Delta t^{p_Q+1}).
 \label{eq:quadrature-local-defect}
\end{equation}

We next consider the point-to-face-average conversion. Suppose that the pointwise fluxes at the face centers are exact, and let $\bar F_{i+\frac12,j}^{h}(t)$ denote the converted face-averaged flux. An order-$p_A$ conversion at a vertical face satisfies
\begin{equation}
 \bar F_{i+\frac12,j}^{h}(t)
 =
 \bar F_{i+\frac12,j}(t)
 +
 \Delta y^{p_A}
 C_A(x_{i+\frac12},y_j,t)
 +
 O(\Delta y^{p_A+1}).
 \label{eq:face-order}
\end{equation}
The smoothness of $C_A$ gives
\begin{equation}
 C_A(x_{i+\frac12},y_j,t)
 -
 C_A(x_{i-\frac12},y_j,t)
 =
 O(\Delta x).
 \label{eq:face-average-cancellation}
\end{equation}
Hence, the difference between the conversion errors at the two vertical faces is $O(\Delta y^{p_A}\Delta x)$, and time averaging preserves this spatial order. After multiplication by $\Delta t/\Delta x$ in \eqref{eq:fully-discrete}, the contribution to the local truncation error is $O(\Delta t\,\Delta y^{p_A})$. The same estimate holds for the horizontal faces, and therefore
\begin{equation}
 D_A
 =
 O(\Delta t\,h^{p_A}).
 \label{eq:face-average-local-defect}
\end{equation}

We then consider characteristic tracing. At a temporal quadrature node $t^{n,\ell}$, let $(x^*,y^*)$ and $(x_h^*,y_h^*)$ denote the exact and numerical characteristic feet associated with a vertical face center, respectively. An order-$p_C$ one-step ODE solver gives
\begin{align}
 x_h^*-x^*
 &=
 \Delta t^{p_C+1}
 C_x(x_{i+\frac12},y_j,t^{n,\ell})
 +
 O(\Delta t^{p_C+2}),
 \nonumber\\
 y_h^*-y^*
 &=
 \Delta t^{p_C+1}
 C_y(x_{i+\frac12},y_j,t^{n,\ell})
 +
 O(\Delta t^{p_C+2}).
 \label{eq:trace-order}
\end{align}
A Taylor expansion about the exact characteristic foot, followed by multiplication by the face velocity, gives
\begin{align}
 &u(x_{i+\frac12},y_j,t^{n,\ell})
 \left[
 a(x_h^*,y_h^*,t^n)
 -
 a(x^*,y^*,t^n)
 \right]
 \nonumber\\
 &\qquad
 =
 \Delta t^{p_C+1}
 C_C(x_{i+\frac12},y_j,t^{n,\ell})
 +
 O(\Delta t^{p_C+2}).
 \label{eq:trace-flux-error}
\end{align}
The smoothness of $C_C$ gives
\begin{equation}
 C_C(x_{i+\frac12},y_j,t^{n,\ell})
 -
 C_C(x_{i-\frac12},y_j,t^{n,\ell})
 =
 O(\Delta x).
 \label{eq:trace-error-difference}
\end{equation}
Hence, the difference between the tracing errors at the two vertical faces is $O(\Delta t^{p_C+1}\Delta x)$, and the point-to-face-average conversion and temporal quadrature preserve this order. After multiplication by $\Delta t/\Delta x$ in \eqref{eq:fully-discrete}, the contribution to the local truncation error is $O(\Delta t^{p_C+2})$. The same estimate holds for the horizontal faces, and therefore
\begin{equation}
 D_C
 =
 O(\Delta t^{p_C+2}).
 \label{eq:trace-local-defect}
\end{equation}

Finally, we consider spatial reconstruction. Let $a_h(x^*,y^*,t^n)$ denote the value reconstructed at the exact characteristic foot. At a vertical face, an order-$p_R$ reconstruction gives the pointwise flux error
\begin{align}
 &u(x_{i+\frac12},y_j,t^{n,\ell})
 \left[
 a_h(x^*,y^*,t^n)
 -
 a(x^*,y^*,t^n)
 \right]
 \nonumber\\
 &\qquad
 =
 h^{p_R}
 C_R(x_{i+\frac12},y_j,t^{n,\ell})
 +
 O(h^{p_R+1}).
 \label{eq:reconstruction-flux-error}
\end{align}
The smoothness of $C_R$ gives
\begin{equation}
 C_R(x_{i+\frac12},y_j,t^{n,\ell})
 -
 C_R(x_{i-\frac12},y_j,t^{n,\ell})
 =
 O(\Delta x).
 \label{eq:reconstruction-error-difference}
\end{equation}
Hence, the difference between the reconstruction errors at the two vertical faces is $O(h^{p_R}\Delta x)$, and the point-to-face-average conversion and temporal quadrature preserve this spatial order. After multiplication by $\Delta t/\Delta x$ in \eqref{eq:fully-discrete}, the contribution to the local truncation error is $O(\Delta t\,h^{p_R})$. The same estimate holds for the horizontal faces, and therefore
\begin{equation}
 D_R
 =
 O(\Delta t\,h^{p_R}).
 \label{eq:reconstruction-local-defect}
\end{equation}
\end{proof}

The temporal and spatial orders of the fully discrete scheme follow from the preceding estimates.

\begin{proposition}[Order compatibility]
\label{prop:order-compatibility}
Under the assumptions of Lemma~\ref{lem:component-errors}, let
\begin{equation}
 p_t=\min(p_Q,p_C+1),
 \qquad
 p_x=\min(p_A,p_R).
 \label{eq:overall-orders}
\end{equation}
The local truncation error of the fully discrete scheme satisfies
\begin{equation}
 D_{ij}^{n+1}
 =
 O(\Delta t^{p_t+1})
 +
 O(\Delta t\,h^{p_x}).
 \label{eq:local-truncation-error}
\end{equation}
Assuming stability, the scheme has formal temporal order $p_t$ and spatial order $p_x$.
\end{proposition}

\begin{proof}
By Lemma~\ref{lem:component-errors}, the temporal contributions satisfy
\begin{equation}
 O(\Delta t^{p_Q+1})
 +
 O(\Delta t^{p_C+2})
 =
 O(\Delta t^{p_t+1}),
\end{equation}
while the spatial contributions satisfy
\begin{equation}
 O(\Delta t\,h^{p_A})
 +
 O(\Delta t\,h^{p_R})
 =
 O(\Delta t\,h^{p_x}).
\end{equation}
Combining these estimates gives \eqref{eq:local-truncation-error}. For a fixed final time, accumulation of the local truncation errors over $O(1/\Delta t)$ time steps under the stability assumption gives temporal order $p_t$ and spatial order $p_x$.
\end{proof}

For a target temporal order $P_t$ and spatial order $P_x$, sufficient conditions are
\begin{equation}
 p_Q\ge P_t,
 \qquad
 p_C\ge P_t-1,
 \qquad
 p_A\ge P_x,
 \qquad
 p_R\ge P_x.
 \label{eq:order-requirements}
\end{equation}
An order-$p_C$ one-step ODE solver gives an error of $O(\Delta t^{p_C+1})$ in the characteristic foot, and cancellation between neighboring face errors then yields $D_C=O(\Delta t^{p_C+2})$. Hence, $p_C\ge P_t-1$ is sufficient for temporal order $P_t$, consistent with the behavior reported in \cite{XiongRussoQiu2019}.

For fourth-order temporal accuracy and fifth-order spatial accuracy, \eqref{eq:order-requirements} requires
\[
 p_Q\ge4,
 \qquad
 p_C\ge3,
 \qquad
 p_A\ge5,
 \qquad
 p_R\ge5.
\]
For prescribed transport problems, we use GL2 temporal quadrature $(p_Q=4)$, RK4 characteristic tracing $(p_C=4)$, CWENO5 reconstruction $(p_R=5)$, and BH6 point-to-face-average conversion $(p_A=6)$. Proposition~\ref{prop:order-compatibility} therefore predicts fourth-order accuracy in time and fifth-order accuracy in space for this combination. The third-order self-consistent characteristic tracing procedures used for the nonlinear systems \cite{QiuRusso2017,XiongRussoQiu2018} also satisfy the tracing requirement $p_C\ge3$ and are compatible with fourth-order temporal accuracy.

\subsection{Fully discrete Fourier stability analysis}
\label{subsec:fourier-stability}

The order condition \eqref{eq:order-requirements} shows that BH4 is not sufficient for fifth-order spatial accuracy. The Fourier analysis below examines the effect of the transverse point-to-face-average conversion on linear stability and provides a further reason for choosing BH6 instead of BH4.

For this analysis, we consider constant-coefficient transport on a periodic uniform grid. In this case, the characteristics are straight lines and RK4 computes the characteristic feet exactly. The nonlinear weights of CWENO5 are set to their optimal values, and the corresponding fifth-order linear reconstruction is denoted by LINEAR5.

\subsubsection{Fourier multipliers of the B--H conversions}

For a fixed vertical grid line $x=x_{i+\frac12}$, consider a Fourier mode of the pointwise flux values in the $y$ direction:
\begin{equation}
 F_j
 =
 \widehat F\,e^{\mathrm i j\theta},
 \qquad
 -\pi\le\theta\le\pi.
 \label{eq:transverse-mode}
\end{equation}
Let
\begin{equation}
 \sigma
 =
 \sin^2\frac{\theta}{2}.
 \label{eq:sigma-def}
\end{equation}
The centered difference operators defined in \eqref{eq:centered-difference} then satisfy
\begin{equation}
 \delta_y^{2m}F_j
 =
 (-4\sigma)^mF_j.
 \label{eq:centered-difference-symbol}
\end{equation}
It follows from \eqref{eq:bh4}--\eqref{eq:bh8} that the Fourier multipliers of the B--H conversions are
\begin{align}
 B_4(\theta)
 &=
 1-\frac16\sigma,
 \nonumber\\
 B_6(\theta)
 &=
 1-\frac16\sigma-\frac{17}{360}\sigma^2,
 \nonumber\\
 B_8(\theta)
 &=
 1-\frac16\sigma-\frac{17}{360}\sigma^2
 -\frac{367}{15120}\sigma^3.
 \label{eq:bh-multipliers}
\end{align}
For comparison, the exact point-to-face-average conversion for the same Fourier mode has the multiplier
\begin{equation}
 S(\theta)
 =
 \frac{\sin(\theta/2)}{\theta/2},
 \qquad
 S(0)=1.
 \label{eq:exact-average-symbol}
\end{equation}

Since $\sigma\in[0,1]$, the three multipliers in \eqref{eq:bh-multipliers} are all decreasing functions of $\sigma$. Their maxima occur at $\sigma=0$ and their minima at $\sigma=1$. Hence,
\begin{align}
 \frac56
 &\le B_4(\theta)\le1,
 \nonumber\\
 \frac{283}{360}
 &\le B_6(\theta)\le1,
 \nonumber\\
 \frac{11519}{15120}
 &\le B_8(\theta)\le1.
 \label{eq:bh-bounds}
\end{align}
Comparison with $S(\theta)$ near $\theta=0$ gives
\begin{equation}
 B_4(\theta)-S(\theta)=O(\theta^4),
 \qquad
 B_6(\theta)-S(\theta)=O(\theta^6),
 \qquad
 B_8(\theta)-S(\theta)=O(\theta^8).
 \label{eq:bh-symbol-orders}
\end{equation}
The bounds in \eqref{eq:bh-bounds} and Parseval's identity show that each B--H conversion is non-expansive in the discrete $\ell^2$ norm. The same conclusions hold for the conversion in the $x$ direction on horizontal faces.

\subsubsection{Amplification factor of the fully discrete scheme}

For $u,v\ge0$, define the Courant numbers
\begin{equation}
 \lambda_x
 =
 \frac{u\Delta t}{\Delta x},
 \qquad
 \lambda_y
 =
 \frac{v\Delta t}{\Delta y}.
 \label{eq:courant-def}
\end{equation}
Consider a Fourier mode of the cell averages:
\begin{equation}
 \bar a_{ij}^{n}
 =
 \widehat a^{\,n}
 e^{\mathrm i(i\theta_x+j\theta_y)},
 \qquad
 (\theta_x,\theta_y)\in[-\pi,\pi]^2.
 \label{eq:2d-fourier-mode}
\end{equation}

We first introduce the Fourier symbol of the one-dimensional LINEAR5 reconstruction. For $\xi\in[-1/2,1/2)$, the reconstruction in the cell $I_i$ can be written as
\begin{equation}
 a_h^n(x_i+\xi\Delta x)
 =
 \sum_{k=-2}^{2}
 r_k(\xi)\bar a_{i+k}^n,
 \label{eq:linear5-reconstruction}
\end{equation}
where $r_k(\xi)$ are determined by the optimal degree-four finite volume polynomial defined in \eqref{eq:cweno-optimal-polynomial}. The corresponding Fourier symbol is
\begin{equation}
 R_5(\theta,\xi)
 =
 \sum_{k=-2}^{2}
 r_k(\xi)e^{\mathrm i k\theta}.
 \label{eq:R5-symbol}
\end{equation}
If the evaluation point lies in a neighboring cell, the symbol satisfies
\begin{equation}
 R_5(\theta,\xi+s)
 =
 e^{\mathrm i s\theta}R_5(\theta,\xi),
 \qquad
 \xi\in[-1/2,1/2),
 \qquad
 s\in\mathbb Z.
 \label{eq:R5-shift}
\end{equation}

At each GL2 temporal node $t^{n,\ell}=t^n+c_\ell\Delta t$, consider the vertical face center $(x_{i+\frac12},y_j)$ and the horizontal face center $(x_i,y_{j+\frac12})$. Relative to the cell center $(x_i,y_j)$, their characteristic feet at $t^n$ have the normalized coordinates
\[
 \left(
 \frac12-c_\ell\lambda_x,
 -c_\ell\lambda_y
 \right)
 \quad\text{and}\quad
 \left(
 -c_\ell\lambda_x,
 \frac12-c_\ell\lambda_y
 \right),
\]
respectively. Applying the dimension-by-dimension LINEAR5 reconstruction at these points and then using GL2 temporal quadrature gives
\begin{align}
 Q_x(\theta_x,\theta_y)
 &=
 \sum_{\ell=1}^{2}
 \omega_\ell
 R_5\left(
 \theta_x,\frac12-c_\ell\lambda_x
 \right)
 R_5\left(
 \theta_y,-c_\ell\lambda_y
 \right),
 \label{eq:Qx}\\
 Q_y(\theta_x,\theta_y)
 &=
 \sum_{\ell=1}^{2}
 \omega_\ell
 R_5\left(
 \theta_x,-c_\ell\lambda_x
 \right)
 R_5\left(
 \theta_y,\frac12-c_\ell\lambda_y
 \right).
 \label{eq:Qy}
\end{align}
Here $c_\ell$ and $\omega_\ell$ are the GL2 nodes and weights given in \eqref{eq:gl2}.

Let $B(\theta)$ denote the Fourier multiplier of the point-to-face-average conversion. For the $x$- and $y$-direction fluxes, the multiplier is evaluated at $\theta_y$ and $\theta_x$, respectively. Substitution of \eqref{eq:2d-fourier-mode} into the fully discrete scheme gives the amplification factor
\begin{equation}
 \begin{aligned}
 G(\theta_x,\theta_y;\lambda_x,\lambda_y)
 ={}&
 1
 -\lambda_x
 \left(1-e^{-\mathrm i\theta_x}\right)
 Q_x(\theta_x,\theta_y)B(\theta_y)
 \\
 &-\lambda_y
 B(\theta_x)Q_y(\theta_x,\theta_y)
 \left(1-e^{-\mathrm i\theta_y}\right).
 \end{aligned}
 \label{eq:G-full}
\end{equation}
Without the B--H conversion, $B(\theta)\equiv1$. The BH4, BH6, and BH8 conversions correspond to $B_4(\theta)$, $B_6(\theta)$, and $B_8(\theta)$, respectively.

\subsubsection{A necessary condition for linear stability}

\begin{proposition}[Necessary stability condition]
\label{prop:high-frequency}
Consider the fully discrete scheme using GL2 temporal quadrature, LINEAR5 reconstruction, and a B--H point-to-face-average conversion with Fourier multiplier $B(\theta)$. A necessary condition for its linear stability region to contain a neighborhood of the origin is
\begin{equation}
 B(\pi)
 \le
 \frac{120}{149}
 \approx
 0.805369.
 \label{eq:high-frequency-threshold}
\end{equation}
\end{proposition}

\begin{proof}
Linear stability requires
$\lvert G(\theta_x,\theta_y;\lambda_x,\lambda_y)\rvert\le1$
for all $(\theta_x,\theta_y)\in[-\pi,\pi]^2$. If the linear stability region contains a neighborhood of the origin, this requirement must hold for
\[
 \lambda_x=\lambda>0,
 \qquad
 \lambda_y=0,
 \qquad
 \theta_x=\varepsilon\to0,
 \qquad
 \theta_y=\pi.
\]
Let $b=B(\pi)$. Substituting these values into \eqref{eq:G-full}, the $y$-direction flux term vanishes, and the amplification factor reduces to
\begin{equation}
 G(\varepsilon,\pi;\lambda,0)
 =
 1
 -
 b\lambda
 \left(1-e^{-\mathrm i\varepsilon}\right)
 Q_x(\varepsilon,\pi).
 \label{eq:G-high-frequency-reduced}
\end{equation}
According to \eqref{eq:Qx},
\begin{equation}
 Q_x(\varepsilon,\pi)
 =
 R_5(\pi,0)
 \sum_{\ell=1}^{2}
 \omega_\ell
 R_5\left(
 \varepsilon,\frac12-c_\ell\lambda
 \right).
 \label{eq:Qx-high-frequency}
\end{equation}

For LINEAR5, evaluation of the optimal degree-four reconstruction
polynomial \eqref{eq:cweno-optimal-polynomial} at $\xi=0$ gives
\begin{equation}
 R_5(\theta,0)
 =
 \frac{1}{1920}
 \left(
 9e^{-2\mathrm i\theta}
 -116e^{-\mathrm i\theta}
 +2134
 -116e^{\mathrm i\theta}
 +9e^{2\mathrm i\theta}
 \right).
 \label{eq:R5-zero-offset-symbol}
\end{equation}
Setting $\theta=\pi$ gives $R_5(\pi,0)=149/120$.

Since LINEAR5 is exact for linear functions, its Fourier symbol
satisfies
\begin{equation}
 R_5(\varepsilon,\xi)
 =
 1+\mathrm i\xi\varepsilon
 +O(\varepsilon^2)
 \qquad
 (\varepsilon\to0).
 \label{eq:R5-small-wave-number}
\end{equation}
For GL2, the nodes and weights are
\[
 c_1=\frac12-\frac{\sqrt3}{6},
 \qquad
 c_2=\frac12+\frac{\sqrt3}{6},
 \qquad
 \omega_1=\omega_2=\frac12.
\]
Equation~\eqref{eq:Qx-high-frequency} therefore gives
\begin{equation}
 Q_x(\varepsilon,\pi)
 =
 \frac{149}{120}
 \left[
 1
 +\frac{\mathrm i}{2}(1-\lambda)\varepsilon
 +O(\varepsilon^2)
 \right].
 \label{eq:Qx-high-frequency-expansion}
\end{equation}
Together with
\begin{equation}
 1-e^{-\mathrm i\varepsilon}
 =
 \mathrm i\varepsilon
 +\frac12\varepsilon^2
 +O(\varepsilon^3),
 \label{eq:flux-difference-expansion}
\end{equation}
this gives
\begin{equation}
 G(\varepsilon,\pi;\lambda,0)
 =
 1
 -\mathrm i\frac{149}{120}b\lambda\varepsilon
 -\frac{149}{240}b\lambda^2\varepsilon^2
 +O(\varepsilon^3).
 \label{eq:G-high-frequency}
\end{equation}
Hence,
\begin{equation}
 \left|
 G(\varepsilon,\pi;\lambda,0)
 \right|^2-1
 =
 \frac{149b(149b-120)}{14400}
 \lambda^2\varepsilon^2
 +
 O(\varepsilon^3).
 \label{eq:high-frequency-expansion}
\end{equation}
If $b>120/149$, the coefficient of $\varepsilon^2$ is positive.
Consequently, for every fixed $\lambda>0$,
$\lvert G(\varepsilon,\pi;\lambda,0)\rvert>1$ when
$\varepsilon$ is sufficiently small and nonzero. Hence, the linear stability region contains no positive interval along the $\lambda_x$-axis and cannot contain a neighborhood of the origin, which proves \eqref{eq:high-frequency-threshold}.
\end{proof}

\begin{figure}[t]
 \centering
 \includegraphics[width=0.62\linewidth]{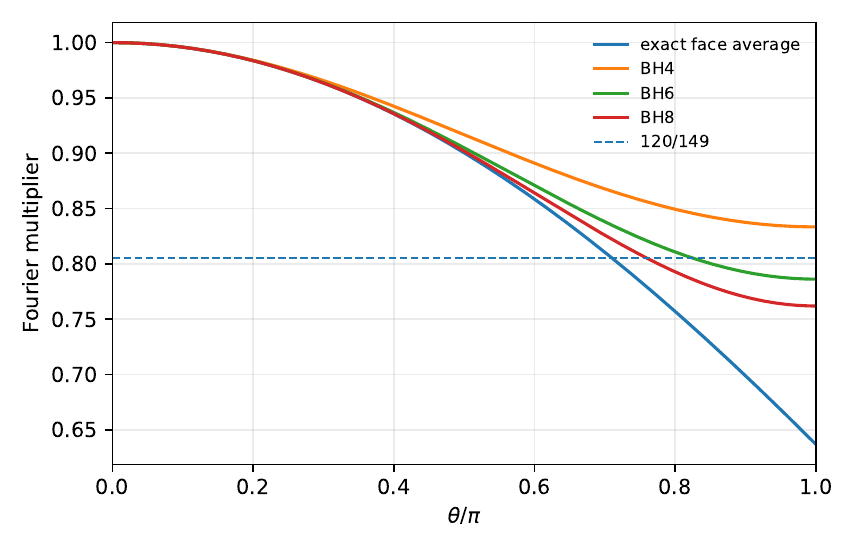}
 \caption{Exact point-to-face-average Fourier multiplier and its fourth-, sixth-, and eighth-order B--H approximations. The dashed line indicates the bound $120/149$ in Proposition~\ref{prop:high-frequency}.}
 \label{fig:bh-multipliers}
\end{figure}

Figure~\ref{fig:bh-multipliers} compares the exact
point-to-face-average multiplier with the BH4, BH6, and BH8
multipliers over the full wave-number range. At $\theta=\pi$, the
multiplier is $1$ without the B--H conversion, while
$B_4(\pi)=5/6$, $B_6(\pi)=283/360$, and
$B_8(\pi)=11519/15120$. The first two values exceed $120/149$,
whereas $B_6(\pi)$ and $B_8(\pi)$ satisfy the necessary condition
\eqref{eq:high-frequency-threshold}. Thus, the linear stability region
cannot contain a neighborhood of the origin either without the
B--H conversion or with BH4. Among the conversions considered here,
BH6 is the lowest-order choice that satisfies both the fifth-order
spatial requirement and the necessary high-frequency stability
condition.

\subsubsection{Numerical stability region}

\begin{figure}[t]
 \centering
 \includegraphics[width=0.76\linewidth]
 {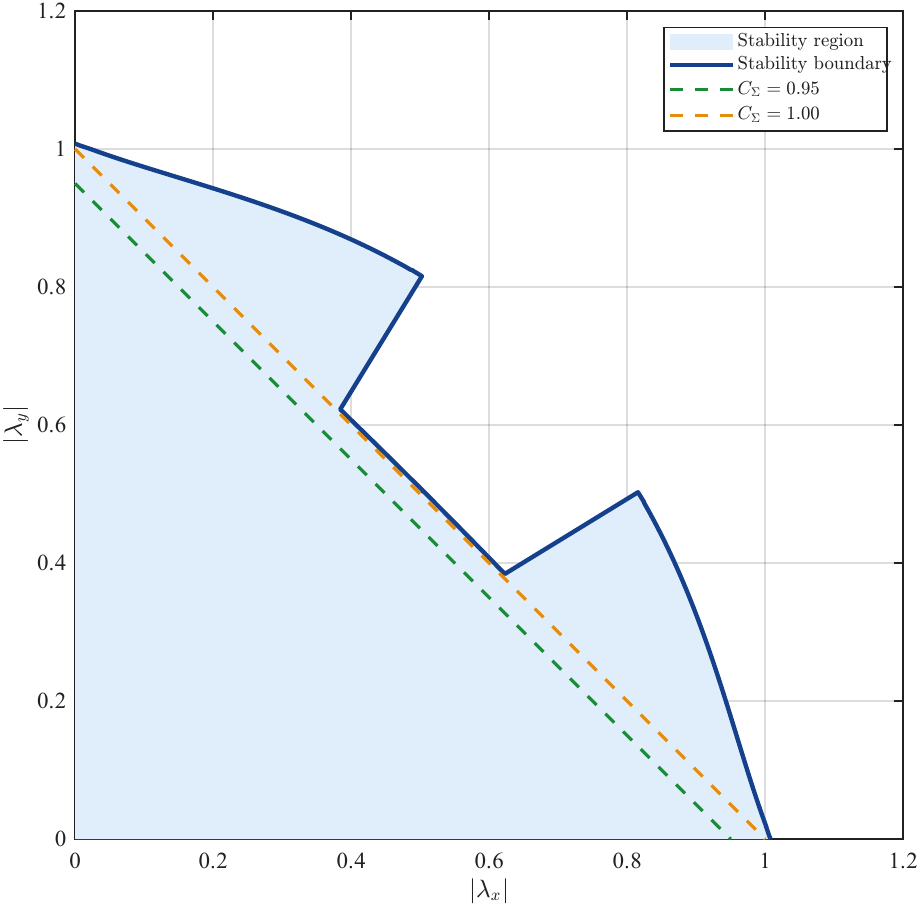}
 \caption{Numerically computed linear stability region in the
 $(|\lambda_x|,|\lambda_y|)$ plane for the fully discrete scheme
 using GL2 temporal quadrature, RK4 characteristic tracing, CWENO5
 reconstruction, and BH6 conversion.}
 \label{fig:stability-region-bh6}
\end{figure}

We next compute the linear stability region of the fully discrete
scheme using GL2 temporal quadrature, RK4 characteristic tracing,
CWENO5 reconstruction, and BH6 point-to-face-average conversion.
In the smooth-limit Fourier analysis, CWENO5 is replaced by
LINEAR5. The corresponding amplification factor is given by
\eqref{eq:G-full} with the BH6 multiplier, and we define
\begin{equation}
 \rho(\lambda_x,\lambda_y)
 =
 \max_{(\theta_x,\theta_y)\in[-\pi,\pi]^2}
 \left|
 G(\theta_x,\theta_y;\lambda_x,\lambda_y)
 \right|.
 \label{eq:rho-def}
\end{equation}
The linear stability region is determined by
\begin{equation}
 \rho(\lambda_x,\lambda_y)\le1.
 \label{eq:vn-condition}
\end{equation}
Changing the signs of the constant velocities only reflects the Fourier variables, so we compute the stability region in the $(|\lambda_x|,|\lambda_y|)$ plane and define the sum-CFL number by
\begin{equation}
 C_\Sigma
 =
 |\lambda_x|+|\lambda_y|.
 \label{eq:sum-cfl-constant}
\end{equation}
As shown in Figure~\ref{fig:stability-region-bh6}, the shaded region represents the numerically computed linear stability region. With BH4 in place of BH6, the same numerical calculation gives a stability region consisting only of the origin, consistent with Proposition~\ref{prop:high-frequency}. The lines $C_\Sigma=0.95$ and $C_\Sigma=1.00$ both lie inside the BH6 stability region, with the latter close to its boundary. We therefore use the target value $C_\Sigma=0.95$ in the numerical experiments of Section~\ref{sec:numerics}.

\section{Numerical experiments}
\label{sec:numerics}

In this section, we first test the method on prescribed divergence-free transport problems, and then apply it to self-consistent kinetic and fluid systems. Unless stated otherwise, the calculations use GL2 temporal quadrature, RK4 characteristic tracing, CWENO5 reconstruction, and BH6 point-to-face-average conversion. For smooth solutions, this combination is expected to achieve fourth-order accuracy in time and fifth-order accuracy in space, as predicted by Proposition~\ref{prop:order-compatibility}.

For the cell-average error
\[
 e_{ij}=\bar a_{ij}-\bar a_{ij}^{\mathrm{ref}},
\]
where $\bar a_{ij}$ is the numerical cell average and
$\bar a_{ij}^{\mathrm{ref}}$ is the exact cell average when available
and the reference numerical cell average otherwise, we use the
following discrete integral norms:
\begin{align}
 \|e\|_{1,h}
 &=\Delta x\Delta y\sum_{i,j}|e_{ij}|, &
 \|e\|_{2,h}
 &=\left(
 \Delta x\Delta y\sum_{i,j}|e_{ij}|^2
 \right)^{1/2}, \nonumber\\
 \|e\|_{\infty,h}
 &=\max_{i,j}|e_{ij}|.
 \label{eq:error-norms}
\end{align}
For two successive refinement levels, the observed order is computed as
\begin{equation}
 p_k
 =\frac{\log(E_k/E_{k+1})}
        {\log(\delta_k/\delta_{k+1})},
 \label{eq:observed-order}
\end{equation}
where $E_k$ denotes the error and $\delta_k$ is either the mesh size $h_k$ or the time step $\Delta t_k$. Conservation is measured by the discrete total mass
\begin{equation}
 M_h^n
 =\Delta x\Delta y\sum_{i,j}\bar a_{ij}^n.
 \label{eq:discrete-mass}
\end{equation}

\subsection{Prescribed divergence-free transport problems}
\label{subsec:linear-tests}

In this subsection, we test the method on constant, space-dependent, and space--time-dependent velocity fields through constant-coefficient advection, rigid-body rotation, and reversible deformation, respectively. Unless otherwise stated, the time step for a prescribed velocity field is selected from a target sum-CFL number $C_\Sigma$ according to
\begin{equation}
 \Delta t
 =
 \frac{C_\Sigma}
 {\displaystyle
 \max_{i,j}
 \left(
 \frac{|u_{ij}^n|}{\Delta x}
 +\frac{|v_{ij}^n|}{\Delta y}
 \right)},
 \label{eq:sum-cfl}
\end{equation}
where $u_{ij}^n$ and $v_{ij}^n$ are the velocity components evaluated at the current time level.

\paragraph{Example 4.1 (Constant-coefficient advection)}

We begin with the constant-coefficient problem
\begin{equation}
 a_t+a_x+\frac12a_y=0,
 \qquad (x,y)\in[-\pi,\pi]^2,
 \label{eq:constant-advection}
\end{equation}
with periodic boundary conditions and initial condition
\begin{equation}
 a_0(x,y)=1+0.2\sin(x+y).
 \label{eq:constant-init}
\end{equation}
The exact solution is
\begin{equation}
 a(x,y,t)=1+0.2\sin(x+y-3t/2).
 \label{eq:constant-exact}
\end{equation}
At $T=1$, the spatial refinement uses the target step
$\Delta t=0.2h^{3/2}$, and Table~\ref{tab:constant-space} shows
approximately fifth-order spatial convergence in all three norms.
The joint refinement uses the target $C_\Sigma=0.95$. Since
$\Delta t=O(h)$, the fourth-order temporal error becomes
dominant as the mesh is refined, and Table~\ref{tab:constant-time}
shows approximately fourth-order convergence governed by the temporal
discretization in all three norms. In both studies, the discrete mass
is conserved to roundoff, with a maximum deviation of
$7.11\times10^{-14}$.

\begin{table}[t]
\centering
\caption{Constant-coefficient advection at $T=1$: spatial refinement with target $\Delta t=0.2h^{3/2}$.}
\label{tab:constant-space}
\scriptsize
\resizebox{\textwidth}{!}{%
\begin{tabular}{rrrrrrrrr}
\toprule
$N$ & $N_t$ & $\max C_\Sigma$
& $\|e\|_{1,h}$ & order
& $\|e\|_{2,h}$ & order
& $\|e\|_{\infty,h}$ & order\\
\midrule
20  & 29  & 0.164643 & 4.369e-04 & --    & 7.372e-05 & --    & 1.452e-05 & --\\
30  & 53  & 0.135132 & 5.738e-05 & 5.007 & 9.673e-06 & 5.009 & 1.875e-06 & 5.050\\
40  & 81  & 0.117893 & 1.324e-05 & 5.098 & 2.255e-06 & 5.061 & 4.362e-07 & 5.068\\
60  & 148 & 0.096783 & 1.688e-06 & 5.079 & 2.896e-07 & 5.063 & 5.751e-08 & 4.997\\
80  & 228 & 0.083766 & 3.928e-07 & 5.069 & 6.773e-08 & 5.050 & 1.386e-08 & 4.945\\
120 & 418 & 0.068536 & 5.060e-08 & 5.054 & 8.788e-09 & 5.037 & 1.856e-09 & 4.960\\
\bottomrule
\end{tabular}}
\end{table}

\begin{table}[t]
\centering
\caption{Constant-coefficient advection at $T=1$: joint refinement with target $C_\Sigma=0.95$.}
\label{tab:constant-time}
\scriptsize
\resizebox{\textwidth}{!}{%
\begin{tabular}{rrrrrrrrr}
\toprule
$N$ & $N_t$ & $\max C_\Sigma$
& $\|e\|_{1,h}$ & order
& $\|e\|_{2,h}$ & order
& $\|e\|_{\infty,h}$ & order\\
\midrule
80  & 21 & 0.909457 & 6.253e-08 & --    & 1.122e-08 & --    & 2.635e-09 & --\\
100 & 26 & 0.918202 & 2.320e-08 & 4.444 & 4.150e-09 & 4.457 & 9.656e-10 & 4.499\\
120 & 31 & 0.924125 & 1.072e-08 & 4.231 & 1.912e-09 & 4.251 & 4.402e-10 & 4.308\\
160 & 41 & 0.931639 & 3.306e-09 & 4.090 & 5.865e-10 & 4.107 & 1.334e-10 & 4.150\\
200 & 51 & 0.936206 & 1.349e-09 & 4.017 & 2.389e-10 & 4.025 & 5.406e-11 & 4.048\\
240 & 61 & 0.939275 & 6.518e-10 & 3.991 & 1.153e-10 & 3.995 & 2.604e-11 & 4.007\\
\bottomrule
\end{tabular}}
\end{table}

\FloatBarrier
\paragraph{Example 4.2 (Rigid-body rotation)}

We next consider the rigid-body rotation problem
\begin{equation}
 a_t-ya_x+xa_y=0,
 \qquad (x,y)\in[-\pi,\pi]^2,
 \label{eq:rigid-rotation}
\end{equation}
with initial condition
\begin{equation}
 a_0(x,y)
 =x^2-y^2+0.15\sin(x/2)+0.10\cos(y/2)
 +0.05\sin((x+y)/2).
 \label{eq:rigid-smooth-init}
\end{equation}
The velocity field $(-y,x)$ generates a counterclockwise rigid-body rotation, and the corresponding exact solution is
\begin{equation}
 a(x,y,t)
 =a_0\bigl(x\cos t+y\sin t,\,-x\sin t+y\cos t\bigr).
 \label{eq:rigid-exact}
\end{equation}
Because the solution is not periodic on the square, the ghost-cell averages are obtained analytically from the exact solution.

At $T=1$, Table~\ref{tab:rotation-space} shows approximately
fifth-order spatial convergence with the target step
$\Delta t=0.1h^{3/2}$, whereas Table~\ref{tab:rotation-time} shows
approximately fourth-order convergence governed by the temporal
discretization with the target $C_\Sigma=0.95$. After accounting for
the accumulated boundary flux, the discrete mass is conserved to
within $4.59\times10^{-14}$.

\begin{table}[t]
\centering
\caption{Rigid-body rotation at $T=1$: spatial refinement with target $\Delta t=0.1h^{3/2}$.}
\label{tab:rotation-space}
\scriptsize
\resizebox{\textwidth}{!}{%
\begin{tabular}{rrrrrrrrr}
\toprule
$N$ & $N_t$ & $\max C_\Sigma$
& $\|e\|_{1,h}$ & order
& $\|e\|_{2,h}$ & order
& $\|e\|_{\infty,h}$ & order\\
\midrule
24 & 75  & 0.320000 & 3.621e-06 & --    & 7.133e-07 & --    & 3.212e-07 & --\\
32 & 115 & 0.278261 & 8.584e-07 & 5.003 & 1.693e-07 & 4.999 & 7.841e-08 & 4.902\\
48 & 212 & 0.226415 & 1.126e-07 & 5.010 & 2.222e-08 & 5.008 & 1.054e-08 & 4.950\\
64 & 326 & 0.196319 & 2.662e-08 & 5.012 & 5.255e-09 & 5.012 & 2.524e-09 & 4.967\\
80 & 455 & 0.175824 & 8.705e-09 & 5.010 & 1.717e-09 & 5.012 & 8.299e-10 & 4.986\\
\bottomrule
\end{tabular}}
\end{table}

\begin{table}[t]
\centering
\caption{Rigid-body rotation at $T=1$: joint refinement with target $C_\Sigma=0.95$.}
\label{tab:rotation-time}
\scriptsize
\resizebox{\textwidth}{!}{%
\begin{tabular}{rrrrrrrrr}
\toprule
$N$ & $N_t$ & $\max C_\Sigma$
& $\|e\|_{1,h}$ & order
& $\|e\|_{2,h}$ & order
& $\|e\|_{\infty,h}$ & order\\
\midrule
32  & 34  & 0.941176 & 9.0354e-07 & --     & 1.9621e-07 & --     & 1.2583e-07 & --\\
48  & 51  & 0.941176 & 1.5108e-07 & 4.411 & 3.2337e-08 & 4.447 & 2.1071e-08 & 4.407\\
64  & 68  & 0.941176 & 4.4220e-08 & 4.271 & 9.4008e-09 & 4.294 & 6.0757e-09 & 4.323\\
80  & 85  & 0.941176 & 1.7358e-08 & 4.191 & 3.6785e-09 & 4.205 & 2.3466e-09 & 4.263\\
96  & 102 & 0.941176 & 8.1579e-09 & 4.141 & 1.7260e-09 & 4.150 & 1.0857e-09 & 4.227\\
128 & 135 & 0.948148 & 2.5792e-09 & 4.003 & 5.4479e-10 & 4.009 & 3.3313e-10 & 4.107\\
160 & 169 & 0.946746 & 1.0357e-09 & 4.089 & 2.1866e-10 & 4.091 & 1.3136e-10 & 4.170\\
\bottomrule
\end{tabular}}
\end{table}

\begin{figure}[t]
 \centering
 \includegraphics[width=0.96\linewidth]{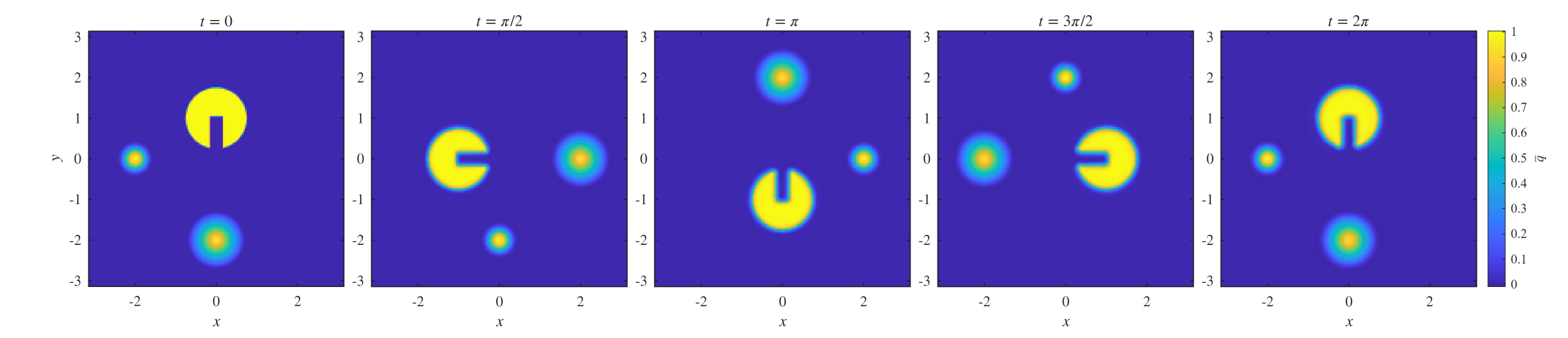}
 \caption{Composite tracer under rigid-body rotation on a $160^2$ mesh with target $C_\Sigma=0.90$ at $t=0$, $\pi/2$, $\pi$, $3\pi/2$, and $2\pi$.}
 \label{fig:rotation-snapshots}
\end{figure}

\begin{figure}[t]
 \centering
 \includegraphics[width=0.83\linewidth]{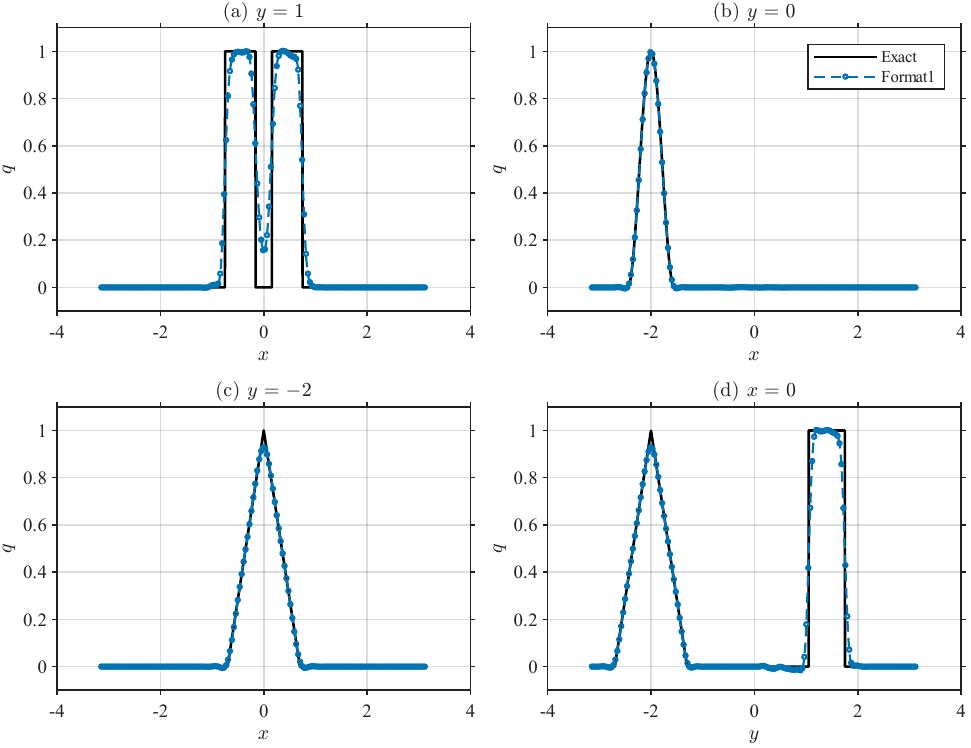}
 \caption{Numerical and exact cross sections of the composite tracer at $T=2\pi$ on a $160^2$ mesh with target $C_\Sigma=0.90$.}
 \label{fig:rotation-cuts}
\end{figure}

To examine shape preservation for nonsmooth data, we use a composite tracer consisting of a slotted disk, a cone, and a cosine bell. The tracer is transported through one full revolution to $T=2\pi$ on a $160^2$ mesh with the target $C_\Sigma=0.90$. Figure~\ref{fig:rotation-snapshots} shows the numerical solution during the rotation, while Figure~\ref{fig:rotation-cuts} compares the final-time cuts with the exact solution. After one full revolution, the shapes of the three components are well preserved, and the discrete mass is conserved to within $9.77\times10^{-15}$.

\FloatBarrier
\paragraph{Example 4.3 (Reversible deformation flow)}

We finally consider the reversible deformation flow problem
\begin{equation}
 a_t+u(x,y,t)a_x+v(x,y,t)a_y=0,
 \qquad (x,y)\in[-\pi,\pi]^2,
 \label{eq:def-transport}
\end{equation}
with periodic boundary conditions. Let
\begin{equation}
 \begin{aligned}
  s(t)&=\sin^2(\pi t),\\
  A(t)&=\frac{\pi}{5}s(t)
  +\frac{1}{200}\sin\bigl(16\pi s(t)\bigr),\\
  B(t)&=\frac{4\pi}{25}s(t)
  +\frac{1}{200}\left[1-\cos\bigl(16\pi s(t)\bigr)\right].
 \end{aligned}
 \label{eq:def-functions}
\end{equation}
The divergence-free velocity field is
\begin{equation}
 \begin{aligned}
  u(x,y,t)
  &=-A'(t)\sin\bigl(y+B(t)\sin x\bigr),\\
  v(x,y,t)
  &=-B'(t)\sin x-B(t)\cos x\,u(x,y,t).
 \end{aligned}
 \label{eq:def-velocity}
\end{equation}
For initial data $a_0$, the exact solution is
\begin{equation}
 a(x,y,t)
 =
 a_0\!\left(
 x+A(t)\sin\bigl(y+B(t)\sin x\bigr),
 y+B(t)\sin x
 \right).
 \label{eq:def-exact}
\end{equation}

For the smooth convergence test, we use the initial condition \eqref{eq:constant-init} and measure the errors at the maximum-deformation time $T=1/2$. Table~\ref{tab:def-space} shows approximately fifth-order spatial convergence with the target step $\Delta t=(2\pi)^{-3/2}h^{3/2}$. For the joint refinement, the fixed time step is determined from the maximum of $|u|/\Delta x+|v|/\Delta y$ over the full space--time domain, with the target $C_\Sigma=0.95$. Table~\ref{tab:def-time} shows approximately fourth-order convergence governed by the temporal discretization. In both studies, the discrete mass is conserved to roundoff, with a maximum deviation of $1.14\times10^{-13}$.

\begin{table}[t]
\centering
\caption{Reversible deformation flow at $T=1/2$: spatial refinement with target $\Delta t=(2\pi)^{-3/2}h^{3/2}$.}
\label{tab:def-space}
\scriptsize
\resizebox{\textwidth}{!}{%
\begin{tabular}{rrrrrrrrr}
\toprule
$N$ & $N_t$ & $\max C_\Sigma$
& $\|e\|_{1,h}$ & order
& $\|e\|_{2,h}$ & order
& $\|e\|_{\infty,h}$ & order\\
\midrule
30  & 83  & 0.1372 & 7.9680e-05 & --     & 1.6550e-05 & --     & 9.7033e-06 & --\\
40  & 127 & 0.1195 & 1.9673e-05 & 4.862 & 4.0645e-06 & 4.881 & 2.3736e-06 & 4.895\\
60  & 233 & 0.0977 & 2.6623e-06 & 4.933 & 5.4725e-07 & 4.945 & 3.1696e-07 & 4.966\\
80  & 358 & 0.0848 & 6.3728e-07 & 4.970 & 1.3074e-07 & 4.977 & 7.5445e-08 & 4.990\\
120 & 658 & 0.0692 & 8.4445e-08 & 4.985 & 1.7288e-08 & 4.990 & 9.8827e-09 & 5.013\\
\bottomrule
\end{tabular}}
\end{table}

\begin{table}[t]
\centering
\caption{Reversible deformation flow at $T=1/2$: joint refinement with target $C_\Sigma=0.95$.}
\label{tab:def-time}
\scriptsize
\resizebox{\textwidth}{!}{%
\begin{tabular}{rrrrrrrrr}
\toprule
$N$ & $N_t$ & $\max C_\Sigma$
& $\|e\|_{1,h}$ & order
& $\|e\|_{2,h}$ & order
& $\|e\|_{\infty,h}$ & order\\
\midrule
100 & 40  & 0.9487 & 3.6441e-06 & --     & 7.2559e-07 & --     & 2.9690e-07 & --\\
140 & 56  & 0.9487 & 8.8339e-07 & 4.212 & 1.7355e-07 & 4.252 & 6.9506e-08 & 4.315\\
180 & 72  & 0.9487 & 3.0607e-07 & 4.218 & 6.0120e-08 & 4.218 & 2.3925e-08 & 4.244\\
220 & 88  & 0.9487 & 1.3227e-07 & 4.181 & 2.6017e-08 & 4.174 & 1.0172e-08 & 4.262\\
260 & 104 & 0.9487 & 6.6229e-08 & 4.141 & 1.3035e-08 & 4.137 & 4.9977e-09 & 4.254\\
300 & 120 & 0.9487 & 3.6789e-08 & 4.108 & 7.2395e-09 & 4.110 & 2.7345e-09 & 4.214\\
\bottomrule
\end{tabular}}
\end{table}

\begin{figure}[t]
 \centering
 \includegraphics[width=0.96\linewidth]{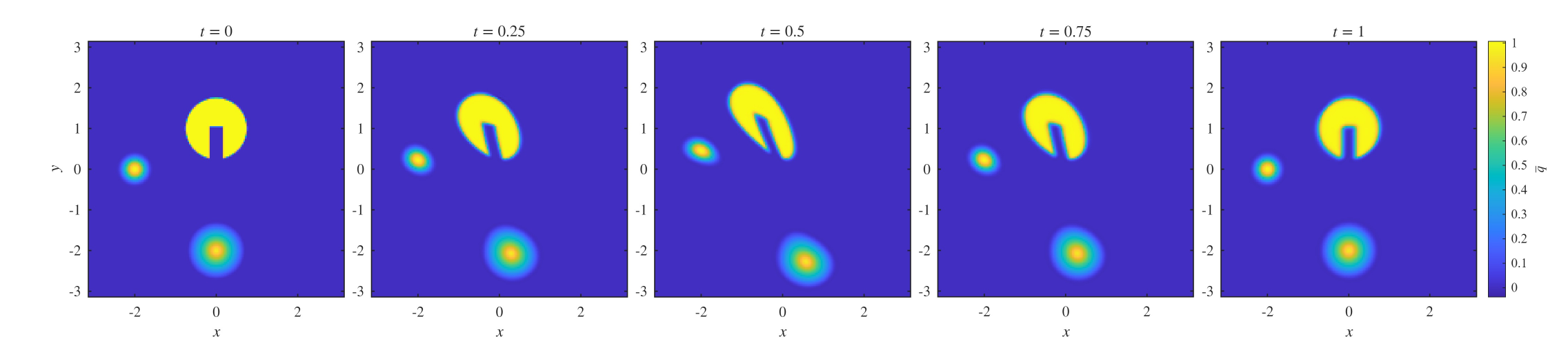}
 \caption{Composite tracer under reversible deformation on a $160^2$ mesh with target $C_\Sigma=0.90$ at $t=0$, $1/4$, $1/2$, $3/4$, and $1$.}
 \label{fig:def-snapshots}
\end{figure}

\begin{figure}[t]
 \centering
 \includegraphics[width=0.83\linewidth]{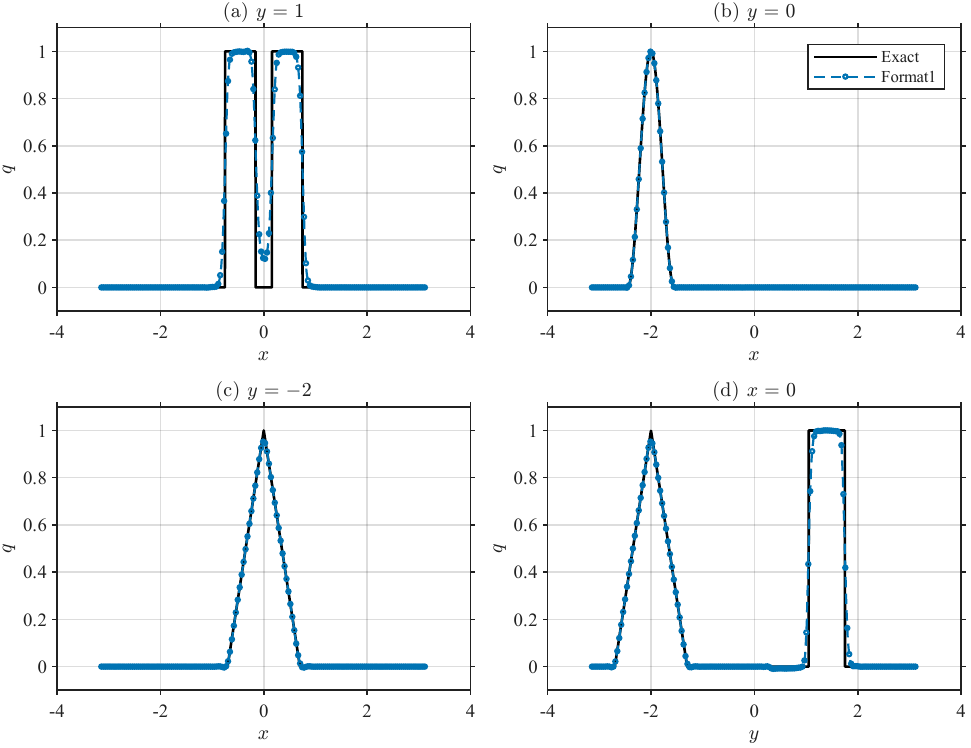}
 \caption{Numerical and exact cross sections of the composite tracer at $T=1$ on a $160^2$ mesh with target $C_\Sigma=0.90$.}
 \label{fig:def-cuts}
\end{figure}

The nonsmooth test uses the composite tracer introduced in Example~4.2. The tracer is advanced for one period to $T=1$ on a $160^2$ mesh with the target $C_\Sigma=0.90$. Figure~\ref{fig:def-snapshots} shows its deformation and recovery, while Figure~\ref{fig:def-cuts} compares the numerical final-time cuts with the exact solution. At $T=1$, the shapes of the three components are well recovered, and the discrete mass is conserved to within $1.33\times10^{-15}$.

\FloatBarrier

\paragraph{Comparison with the method of Zheng et al.}

We compare our method (referred to as Method~A) with the fourth-order conservative non-splitting SL-FV-WENO method of Zheng et al.~\cite{ZhengCaiQiuQiu2022} (referred to as Method~B). Method~A computes conservative face fluxes by backward characteristic tracing and B--H point-to-face-average conversion, whereas Method~B is based on the geometric construction and integration of curved upstream cells.

The comparison is performed for the joint refinement study of the reversible deformation flow using the same numerical settings. The two serial Fortran codes are run in the same computational environment with identical compiler options. As shown in Table~\ref{tab:zheng-comparison}, both methods exhibit approximately fourth-order convergence. On these meshes, Method~B gives $L^2$ errors $10.2$--$10.4$ times those of Method~A and takes $2.20$--$2.33$ times as long to run.

\begin{table}[t]
\centering
\caption{Joint-refinement comparison between Methods~A and B for the reversible deformation flow at $T=1/2$ with target $C_\Sigma=0.95$. Methods~A and B denote our method and the method of Zheng et al., respectively.}
\label{tab:zheng-comparison}
\scriptsize
\resizebox{\textwidth}{!}{%
\begin{tabular}{rrrrrrrrr}
\toprule
$N$
& \multicolumn{3}{c}{Method A}
& \multicolumn{3}{c}{Method B}
& \multicolumn{2}{c}{Ratio (B/A)}\\
\cmidrule(lr){2-4}
\cmidrule(lr){5-7}
\cmidrule(lr){8-9}
& $\|e\|_{2,h}$ & order & time (s)
& $\|e\|_{2,h}$ & order & time (s)
& error & time\\
\midrule
100 & 7.256e-07 & --    & 0.702
    & 7.391e-06 & --    & 1.637
    & 10.186 & 2.332\\
140 & 1.735e-07 & 4.252 & 1.910
    & 1.787e-06 & 4.220 & 4.426
    & 10.296 & 2.317\\
180 & 6.012e-08 & 4.218 & 4.073
    & 6.244e-07 & 4.184 & 9.431
    & 10.386 & 2.315\\
220 & 2.602e-08 & 4.174 & 7.436
    & 2.707e-07 & 4.164 & 17.123
    & 10.406 & 2.303\\
260 & 1.303e-08 & 4.137 & 12.297
    & 1.355e-07 & 4.144 & 27.291
    & 10.393 & 2.219\\
300 & 7.239e-09 & 4.110 & 18.866
    & 7.505e-08 & 4.127 & 41.479
    & 10.367 & 2.199\\
\bottomrule
\end{tabular}}
\end{table}

\FloatBarrier
\subsection{Self-consistent kinetic and fluid systems}

In this subsection, we apply the method to three self-consistent systems: the Vlasov--Poisson, guiding-center, and incompressible Euler equations. Each system can be written as a two-dimensional transport equation with a divergence-free advecting field and therefore fits the conservative framework developed in Section~\ref{sec:method}. Unlike the prescribed velocity fields considered in the previous subsection, the advecting fields are determined by the evolving solutions. We therefore replace RK4
tracing with the third-order self-consistent characteristic tracing
procedures developed in \cite{QiuRusso2017,XiongRussoQiu2018}. Although these procedures are formulated in terms of pointwise quantities, they can be incorporated into the present finite volume framework through high-order spatial approximations between cell averages and point values. The pointwise solution and field values required for characteristic tracing are reconstructed from the cell averages, while the resulting pointwise fluxes are converted to face averages before the conservative update. According to the order condition in Proposition~\ref{prop:order-compatibility}, third-order characteristic tracing is sufficient to retain fourth-order accuracy in time. For each system, we present the numerical evolution and monitor the relevant conserved quantities and long-time diagnostics.

\subsubsection{Vlasov--Poisson system}

We consider the Vlasov--Poisson (VP) system in one space and one velocity dimension, with $x\in\Omega_x=[0,L_x]$ and $v\in\mathbb R$:
\begin{equation}
 \begin{aligned}
  f_t+v f_x+E(x,t)f_v&=0,\\
  E(x,t)&=-\phi_x(x,t),\\
  -\phi_{xx}(x,t)&=\rho(x,t),
 \end{aligned}
 \label{eq:vp-system}
\end{equation}
where $x$ and $v$ denote the spatial position and particle velocity, respectively, $f(x,v,t)$ is the particle distribution function, $E(x,t)$ is the electric field, and $\phi(x,t)$ is the self-consistent electrostatic potential. The charge density is defined by
\begin{equation}
 \rho(x,t)=\int_{\mathbb R}f(x,v,t)\,dv-\rho_0,
 \qquad
 \rho_0=\frac{1}{L_x}\int_0^{L_x}\int_{\mathbb R}f(x,v,0)\,dv\,dx,
 \label{eq:vp-charge-density}
\end{equation}
where $\rho_0$ is the uniform neutralizing background density.

Periodic boundary conditions are imposed in $x$. For the numerical calculations, the velocity domain is truncated to $[-v_{\max},v_{\max}]$, and the numerical flux is set to zero at its endpoints. The advecting field $(v,E)$ is divergence free in the $(x,v)$ phase space because $\partial_xv+\partial_vE=0$.

The characteristic equations are
\begin{equation}
 \frac{dX}{dt}=V,
 \qquad
 \frac{dV}{dt}=E(X,t).
 \label{eq:vp-characteristics}
\end{equation}
Since the electric field is determined by the evolving distribution function, the field and the characteristic feet are computed together using the third-order self-consistent tracing procedure of \cite{QiuRusso2017}.

For sufficiently smooth solutions, the mass, the $L^1$ and $L^2$ norms, the total energy, and the entropy remain constant in time:
\begin{align}
 M(t)
 &=\int_{\Omega_x}\int_{\mathbb R}f(x,v,t)\,dv\,dx,\nonumber\\
 \|f(t)\|_p
 &=\left(\int_{\Omega_x}\int_{\mathbb R}|f(x,v,t)|^p\,dv\,dx\right)^{1/p},
 \qquad p=1,2,
 \label{eq:vp-norms}
\end{align}
\begin{equation}
 \mathcal E(t)
 =\frac12\int_{\Omega_x}\int_{\mathbb R}v^2f(x,v,t)\,dv\,dx
 +\frac12\int_{\Omega_x}E(x,t)^2\,dx,
 \label{eq:vp-energy}
\end{equation}
and
\begin{equation}
 S(t)
 =\int_{\Omega_x}\int_{\mathbb R}f(x,v,t)\log f(x,v,t)\,dv\,dx.
 \label{eq:vp-physical-entropy}
\end{equation}

In the computations, the conservation of each discrete quantity $Q_h$ is measured by its relative deviation $(Q_h(t)-Q_h(0))/|Q_h(0)|$. Since our method is not positivity preserving, negative cell averages may occur. The discrete mass and the $L^1$ norm are therefore monitored separately, and the entropy is evaluated using the modified definition
\begin{equation}
 S_h(t)
 =\Delta x\Delta v\sum_{i,j}\bar f_{ij}(t)\log|\bar f_{ij}(t)|,
 \qquad
 0\log0:=0.
 \label{eq:vp-entropy}
\end{equation}

Given a target sum-CFL number $C_\Sigma^{\mathrm{VP}}$, the time step is selected as
\begin{equation}
 \Delta t
 =
 \frac{C_\Sigma^{\mathrm{VP}}}
 {v_{\max}/\Delta x+\max_i|E_i|/\Delta v}.
 \label{eq:vp-cfl}
\end{equation}
Unless stated otherwise, we use $C_\Sigma^{\mathrm{VP}}=0.95$.

Following \cite{XiongRussoQiu2019}, we consider weak Landau damping, strong Landau damping, two-stream instability, and symmetric two-stream instability.

\begin{figure}[t]
 \centering
 \includegraphics[width=0.92\linewidth]{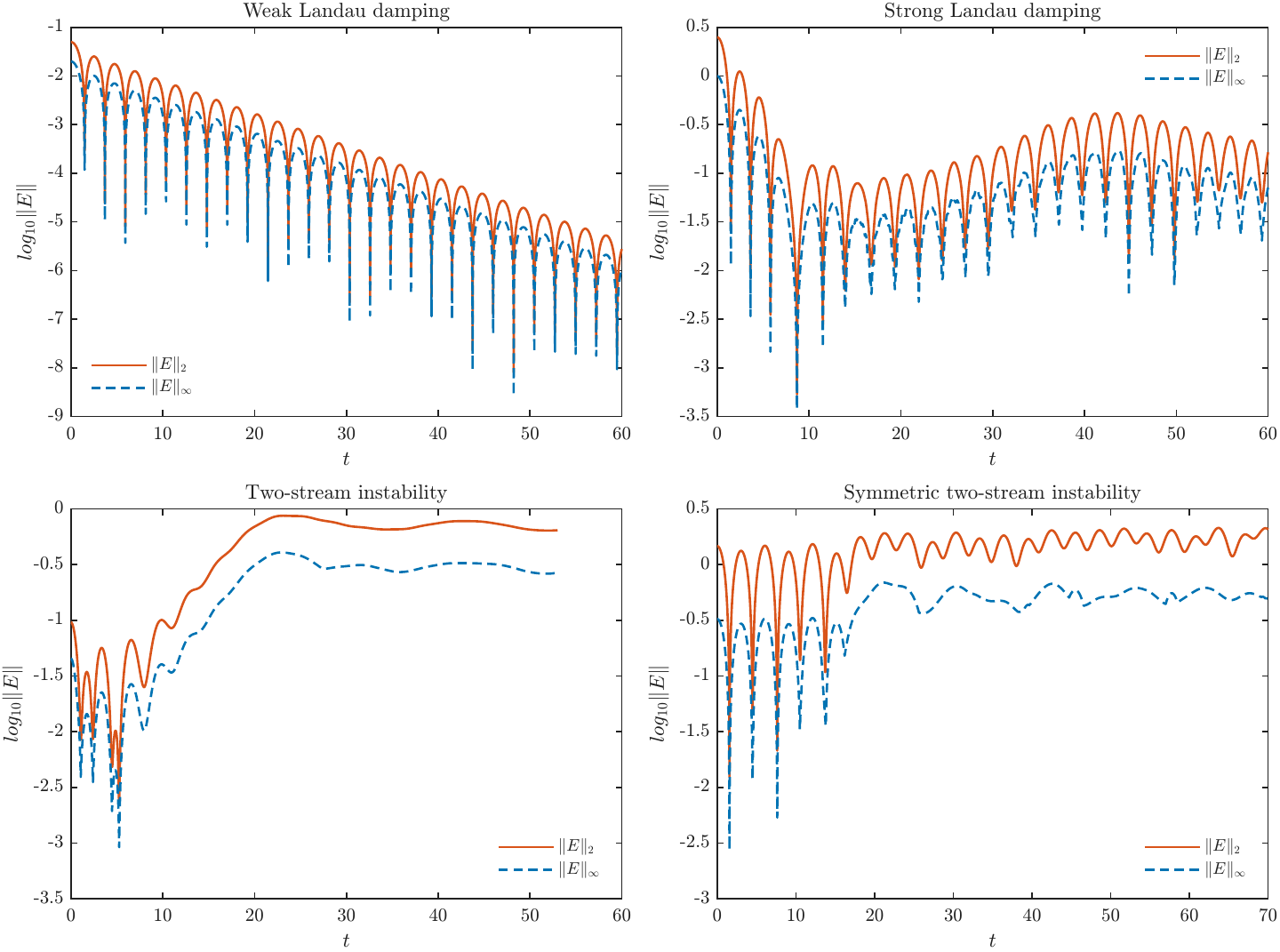}
 \caption{Time histories of $\log_{10}\|E\|_2$ and $\log_{10}\|E\|_\infty$ for weak Landau damping, strong Landau damping, two-stream instability, and symmetric two-stream instability. Panel (a) uses a $128\times384$ grid, panels (b) and (c) use $128^2$ grids, and panel (d) uses a $256^2$ grid. The target is $C_\Sigma^{\mathrm{VP}}=0.95$.}
 \label{fig:vp-fields}
\end{figure}

\paragraph{Example 4.4 (Weak Landau damping)}

We first consider weak Landau damping with the initial distribution
\begin{equation}
f_0(x,v)=\frac{e^{-v^2/2}}{\sqrt{2\pi}}\left(1+0.01\cos(0.5x)\right), \qquad (x,v)\in[0,4\pi]\times[-7,7].
\label{eq:weak-landau}
\end{equation}

\begin{figure}[t]
 \centering
 \includegraphics[width=0.90\linewidth]{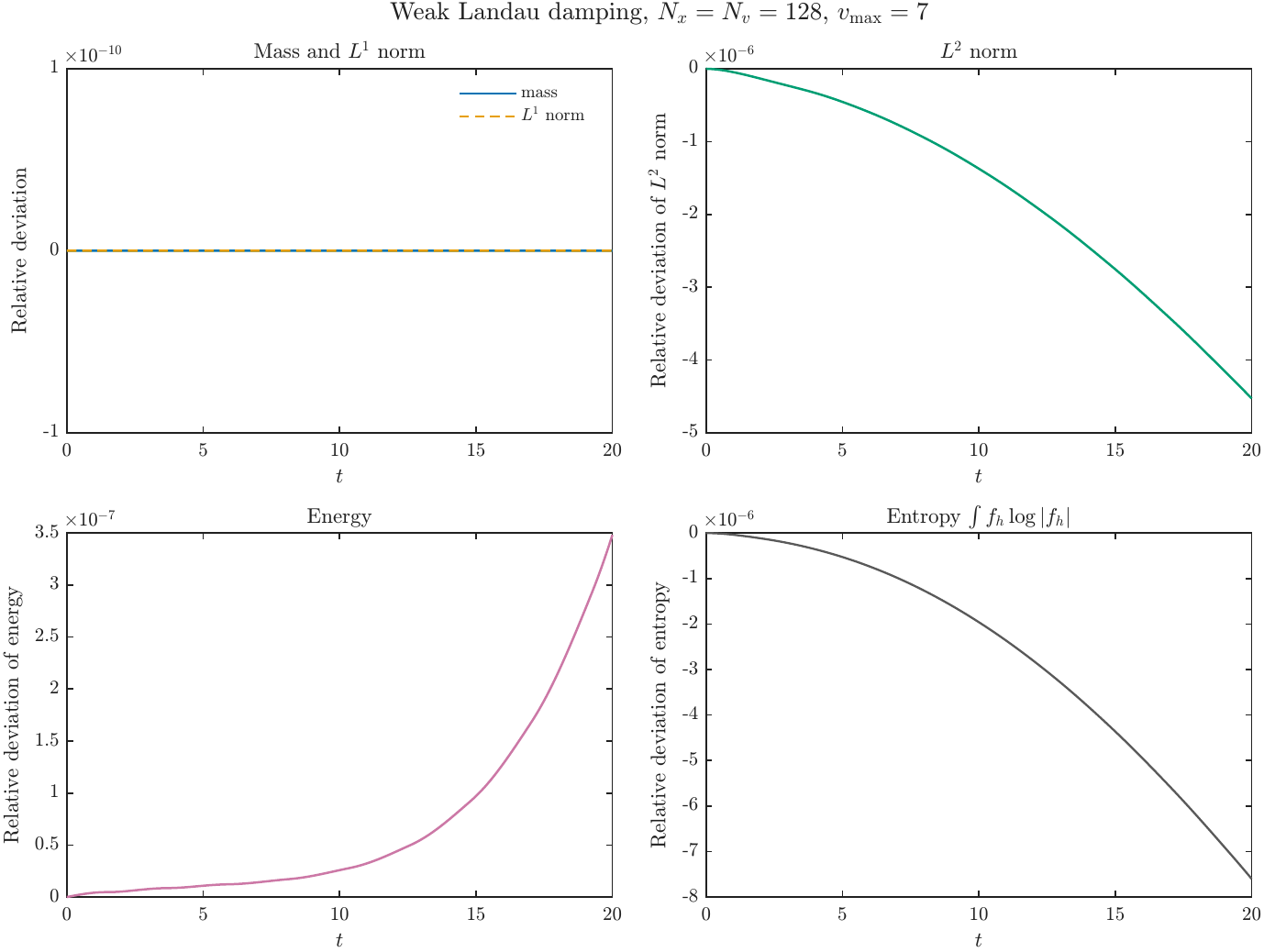}
 \caption{Relative deviations of the mass, the discrete $L^1$ and $L^2$ norms, the total energy, and the modified entropy for weak Landau damping on a $128^2$ grid with $v_{\max}=7$ through $T=20$. The target is $C_\Sigma^{\mathrm{VP}}=0.95$.}
 \label{fig:vp-weak}
\end{figure}

Figure~\ref{fig:vp-fields}(a) shows the time histories of $\log_{10}\|E\|_2$ and $\log_{10}\|E\|_\infty$ computed on a $128\times384$ grid through $T=60$. Figure~\ref{fig:vp-weak} shows the relative deviations of the discrete mass, the $L^1$ and $L^2$ norms, the total energy, and the modified entropy on a $128^2$ grid through $T=20$. These quantities are all well preserved, and the results are comparable to those reported in \cite{QiuRusso2017,XiongRussoQiu2019}.

\paragraph{Example 4.5 (Strong Landau damping)}

We next consider strong Landau damping with the initial distribution
\begin{equation}
f_0(x,v)=\frac{e^{-v^2/2}}{\sqrt{2\pi}}\left(1+0.5\cos(0.5x)\right), \qquad (x,v)\in[0,4\pi]\times[-7,7].
\label{eq:strong-landau}
\end{equation}

\begin{figure}[t]
\centering
\includegraphics[width=0.90\linewidth]{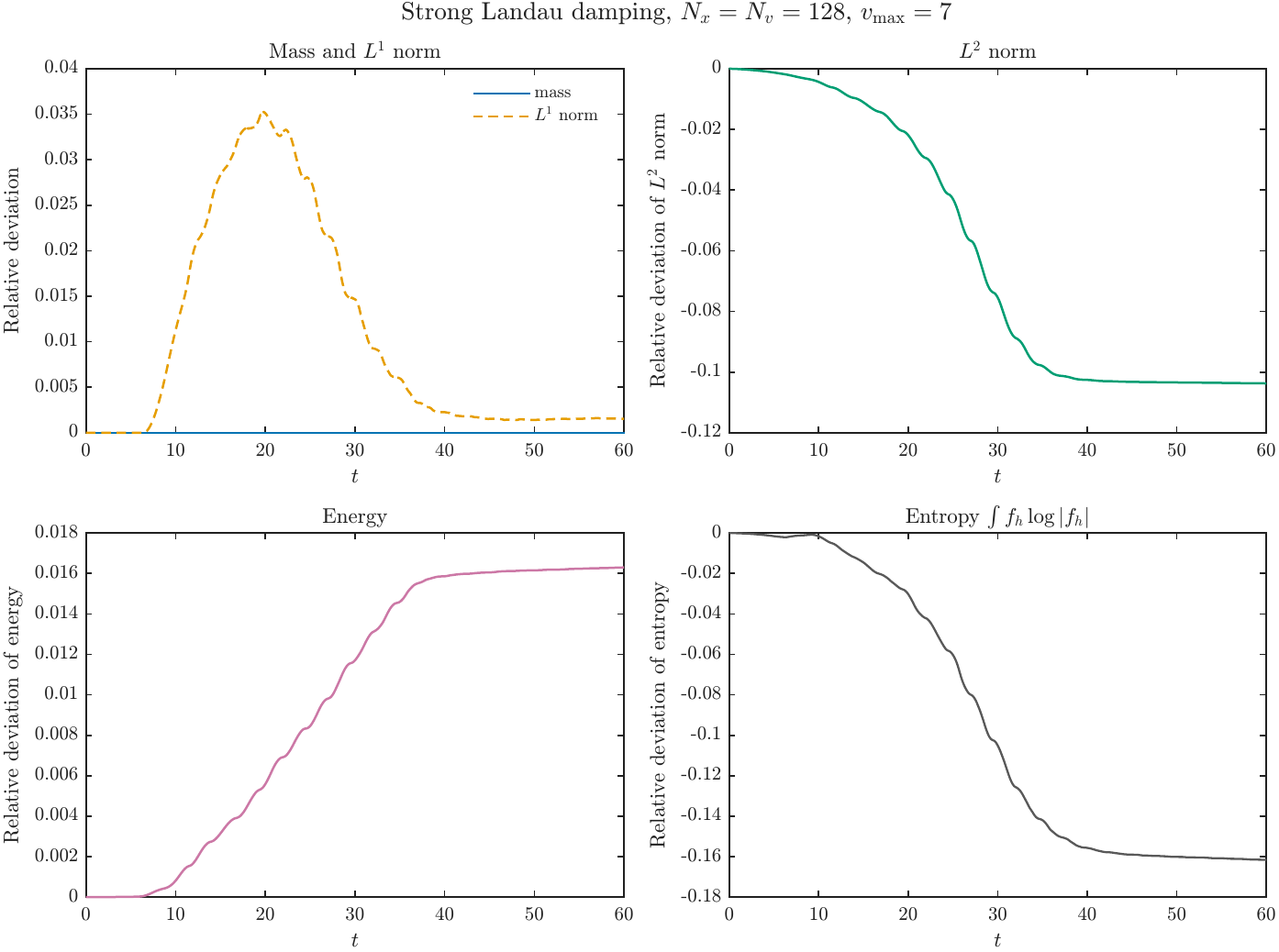}
\caption{Relative deviations of the mass, the discrete $L^1$ and $L^2$ norms, the total energy, and the modified entropy for strong Landau damping on a $128^2$ grid with $v_{\max}=7$ through $T=60$. The target is $C_\Sigma^{\mathrm{VP}}=0.95$.}
\label{fig:vp-strong}
\end{figure}

Figure~\ref{fig:vp-fields}(b) shows the time histories of $\log_{10}\|E\|_2$ and $\log_{10}\|E\|_\infty$ computed on a $128^2$ grid through $T=60$. Figure~\ref{fig:vp-strong} shows the relative deviations of the discrete mass, the $L^1$ and $L^2$ norms, the total energy, and the modified entropy. The electric-field evolution and the diagnostic histories are comparable to those reported in \cite{QiuRusso2017,XiongRussoQiu2019}. The discrete mass is conserved to roundoff, whereas the $L^1$ norm shows a visible variation because our method is not positivity preserving.

We also use this example to test the spatial and temporal accuracy of the method. For the spatial study, the errors are measured at $T=0.1$ on meshes with $N_x=N_v=16,32,64,128,256$, using the common time step $\Delta t=5\times10^{-4}$. A solution computed on a $512^2$ grid is conservatively restricted to each coarse grid and used as the reference solution. Table~\ref{tab:vp-strong-space} shows approximately fifth-order spatial convergence in the asymptotic regime. For the temporal study, the mesh is fixed at $256^2$, and the solutions obtained with $N_t=17,19,21,23$ are compared with a reference solution computed on the same mesh using $N_t=3218$. For this study only, CWENO5 is replaced by a ninth-order linear reconstruction while the BH6 conversion is retained, so that the spatial error does not mask the temporal convergence. Table~\ref{tab:vp-strong-time} shows approximately fourth-order temporal convergence in all three norms.

\begin{table}[t]
\centering
\caption{Spatial convergence for strong Landau damping at $T=0.1$ with $\Delta t=5\times10^{-4}$. The reference solution is computed on a $512^2$ grid and conservatively restricted to each coarse grid.}
\label{tab:vp-strong-space}
\scriptsize
\resizebox{\textwidth}{!}{%
\begin{tabular}{rrrrrrrr}
\toprule
$N_x\times N_v$ & $\max C_\Sigma^{\mathrm{VP}}$ & $L^1$ error & order & $L^2$ error & order & $L^\infty$ error & order\\
\midrule
$16^2$  & 0.005017 & 3.916e-02 & --    & 5.329e-03 & --    & 1.519e-03 & --\\
$32^2$  & 0.010050 & 2.790e-03 & 3.811 & 5.244e-04 & 3.345 & 2.685e-04 & 2.501\\
$64^2$  & 0.020108 & 1.085e-04 & 4.685 & 1.776e-05 & 4.884 & 5.718e-06 & 5.553\\
$128^2$ & 0.040221 & 3.358e-06 & 5.014 & 5.438e-07 & 5.029 & 1.663e-07 & 5.104\\
$256^2$ & 0.080444 & 9.569e-08 & 5.133 & 1.534e-08 & 5.147 & 5.137e-09 & 5.017\\
\bottomrule
\end{tabular}}
\end{table}

\begin{table}[t]
\centering
\caption{Temporal convergence for strong Landau damping at $T=0.1$ on the fixed $256^2$ grid. The reference solution is computed on the same grid with $N_t=3218$, and the orders are calculated using the actual time-step ratios.}
\label{tab:vp-strong-time}
\scriptsize
\resizebox{\textwidth}{!}{%
\begin{tabular}{rrrrrrrrr}
\toprule
$N_x\times N_v$ & $N_t$ & $\max C_\Sigma^{\mathrm{VP}}$ & $L^1$ error & order & $L^2$ error & order & $L^\infty$ error & order\\
\midrule
$256^2$ & 17 & 0.946395 & 4.658e-11 & --     & 6.565e-12 & --     & 1.726e-12 & --\\
$256^2$ & 19 & 0.846775 & 2.998e-11 & 3.961 & 4.215e-12 & 3.984 & 1.107e-12 & 3.995\\
$256^2$ & 21 & 0.766129 & 2.020e-11 & 3.946 & 2.833e-12 & 3.971 & 7.419e-13 & 3.995\\
$256^2$ & 23 & 0.699509 & 1.413e-11 & 3.928 & 1.978e-12 & 3.949 & 5.159e-13 & 3.993\\
\bottomrule
\end{tabular}}
\end{table}

\paragraph{Example 4.6 (Two-stream instability)}

We then consider the two-stream instability with the initial distribution
\begin{equation}
\begin{aligned}
f_0(x,v)&=\frac{2}{7\sqrt{2\pi}}(1+5v^2)e^{-v^2/2}\left[1+0.01\left(\cos\frac{x}{2}+\frac{\cos x+\cos(3x/2)}{1.2}\right)\right],\\
(x,v)&\in[0,4\pi]\times[-7,7].
\end{aligned}
\label{eq:twostream-init}
\end{equation}

\begin{figure}[t]
\centering
\includegraphics[width=0.90\linewidth]{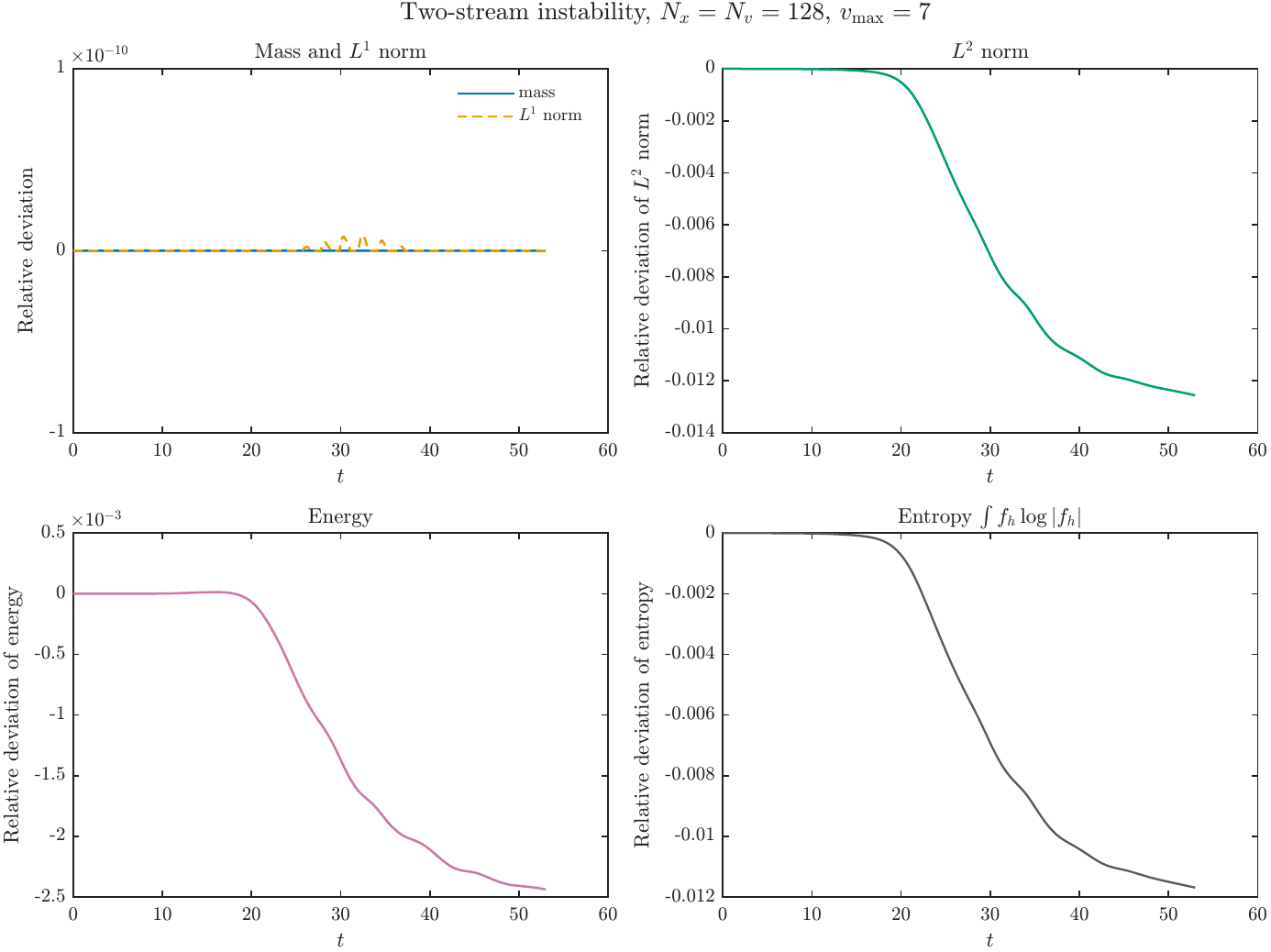}
\caption{Relative deviations of the mass, the discrete $L^1$ and $L^2$ norms, the total energy, and the modified entropy for the two-stream instability on a $128^2$ grid with $v_{\max}=7$ through $T=53$. The target is $C_\Sigma^{\mathrm{VP}}=0.95$.}
\label{fig:vp-twostream}
\end{figure}

\begin{figure}[t]
\centering
\includegraphics[width=0.94\linewidth]{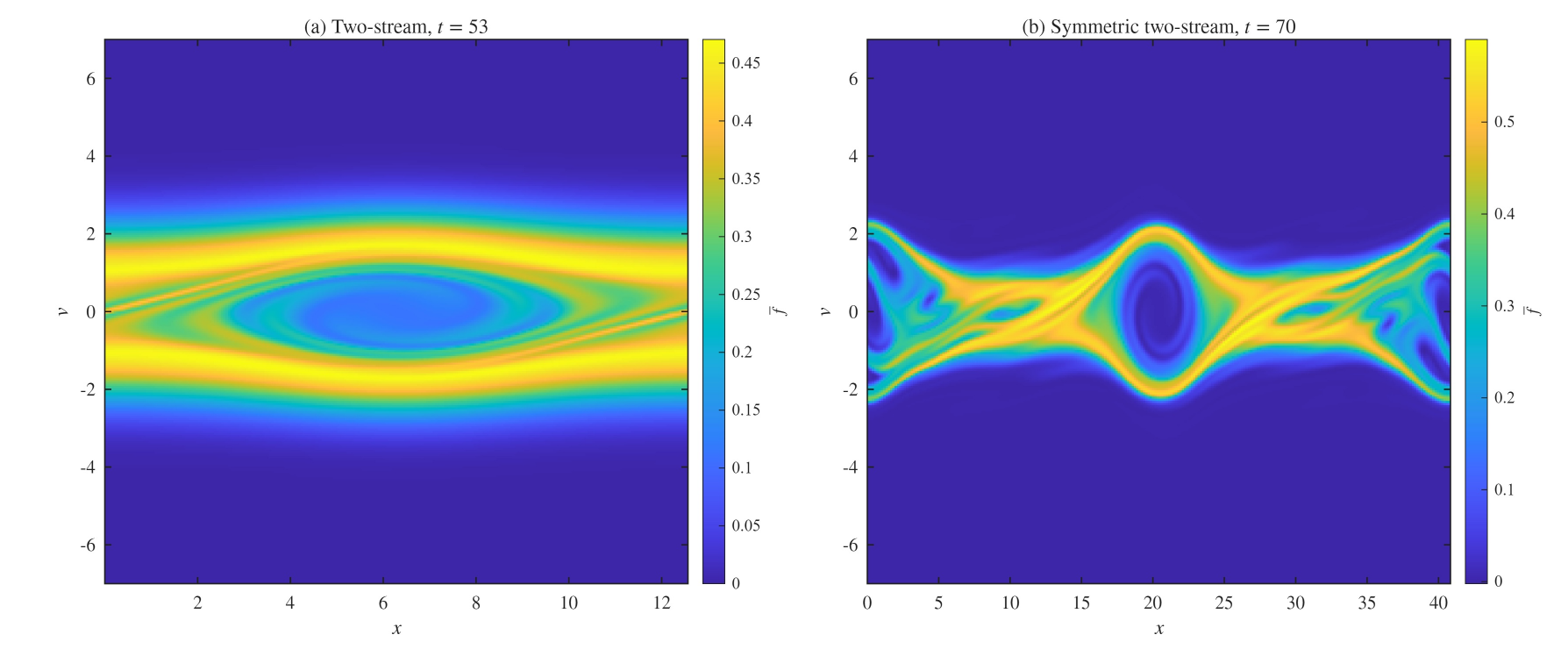}
\caption{Phase-space densities computed on $256^2$ grids for the two-stream instability at $T=53$ and the symmetric two-stream instability at $T=70$. The target is $C_\Sigma^{\mathrm{VP}}=0.95$.}
\label{fig:vp-phase-space}
\end{figure}

Figure~\ref{fig:vp-fields}(c) shows the time histories of $\log_{10}\|E\|_2$ and $\log_{10}\|E\|_\infty$ computed on a $128^2$ grid through $T=53$. Figure~\ref{fig:vp-twostream} shows the relative deviations of the discrete mass, the $L^1$ and $L^2$ norms, the total energy, and the modified entropy. The electric-field evolution and the diagnostic histories are comparable to those reported in \cite{QiuRusso2017,XiongRussoQiu2019}. The discrete mass is conserved to roundoff, while the relative deviation of the $L^1$ norm remains on the order of $10^{-11}$ despite the lack of positivity preservation. The numerical solution at $T=53$ computed on a $256^2$ grid is shown in Figure~\ref{fig:vp-phase-space}(a).

\paragraph{Example 4.7 (Symmetric two-stream instability)}

We finally consider the symmetric two-stream instability with the initial distribution
\begin{equation}
\begin{aligned}
f_0(x,v)&=\frac{e^{-(v-u_0)^2/(2v_{\mathrm{th}}^2)}+e^{-(v+u_0)^2/(2v_{\mathrm{th}}^2)}}{2v_{\mathrm{th}}\sqrt{2\pi}}\left(1+0.05\cos\frac{2x}{13}\right),\\
(x,v)&\in[0,13\pi]\times[-7,7],
\end{aligned}
\label{eq:symmetric-twostream}
\end{equation}
where $u_0=0.99$ and $v_{\mathrm{th}}=0.3$. 

\begin{figure}[t]
\centering
\includegraphics[width=0.90\linewidth]{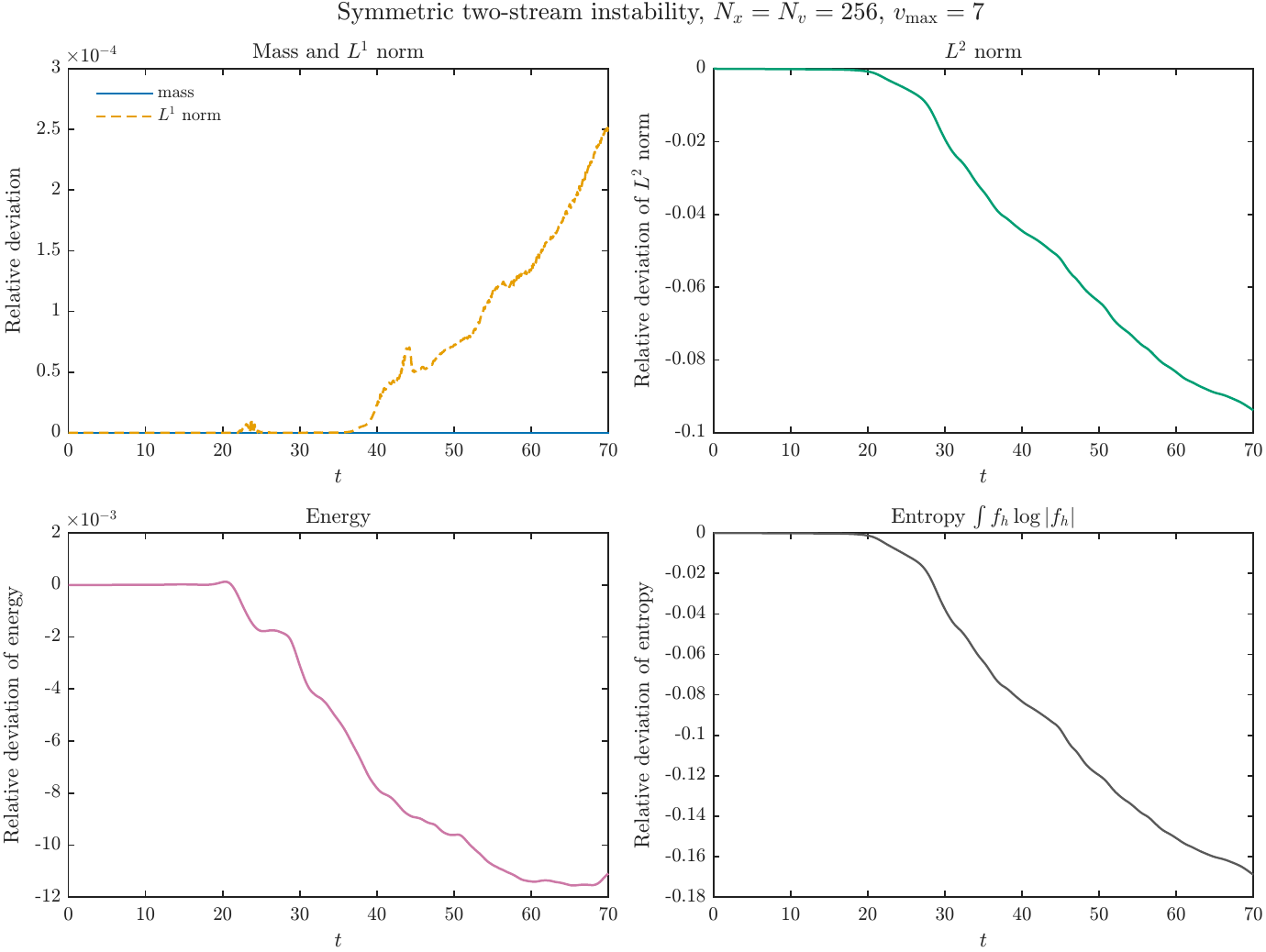}
\caption{Relative deviations of the mass, the discrete $L^1$ and $L^2$ norms, the total energy, and the modified entropy for the symmetric two-stream instability on a $256^2$ grid with $v_{\max}=7$ through $T=70$. The target is $C_\Sigma^{\mathrm{VP}}=0.95$.}
\label{fig:vp-symmetric}
\end{figure}

Figure~\ref{fig:vp-fields}(d) shows the time histories of $\log_{10}\|E\|_2$ and $\log_{10}\|E\|_\infty$ computed on a $256^2$ grid through $T=70$. Figure~\ref{fig:vp-symmetric} shows the relative deviations of the discrete mass, the $L^1$ and $L^2$ norms, the total energy, and the modified entropy. The electric-field evolution and the deviations of the $L^2$ norm, total energy, and modified entropy are comparable to those reported in \cite{QiuRusso2017,XiongRussoQiu2019}. The discrete mass is conserved to roundoff, whereas the $L^1$ norm shows a visible variation because our method is not positivity preserving. The numerical solution at $T=70$ computed on a $256^2$ grid is shown in Figure~\ref{fig:vp-phase-space}(b).

\FloatBarrier
\subsubsection{Guiding-center Vlasov model}

We consider the two-dimensional guiding-center Vlasov model on a periodic domain $\Omega$:
\begin{equation}
\rho_t+\partial_x(\rho E_2)+\partial_y(-\rho E_1)=0, \qquad \bm E=(E_1,E_2)=-\nabla\phi, \qquad -\Delta\phi=\rho,
\label{eq:gc-system}
\end{equation}
where $\rho(x,y,t)$ is the charge density, $\phi(x,y,t)$ is the electrostatic potential, and $\bm E(x,y,t)$ is the electric field. Since $\partial_xE_2-\partial_yE_1=0$, the advecting field $(E_2,-E_1)$ is divergence free.

For sufficiently smooth periodic solutions, the mass, field energy, and enstrophy should remain constant in time:
\begin{equation}
 \begin{aligned}
  M(t)
  &=\int_\Omega \rho(x,y,t)\,dx\,dy,\\
  \mathcal E(t)
  &=\int_\Omega |\bm E(x,y,t)|^2\,dx\,dy,\\
  \|\rho(t)\|_2^2
  &=\int_\Omega \rho(x,y,t)^2\,dx\,dy.
 \end{aligned}
 \label{eq:gc-invariants}
\end{equation}
In the computations, the conservation of the field energy and enstrophy is measured by the relative deviation $(Q_h(t)-Q_h(0))/|Q_h(0)|$. Since the initial mass in the example below is zero, mass conservation is measured by the absolute deviation $|M_h(t)-M_h(0)|$.

Given a target sum-CFL number $C_\Sigma^{\mathrm{GC}}$, the time step is selected as
\begin{equation}
\Delta t=\frac{C_\Sigma^{\mathrm{GC}}}{\displaystyle\max_{i,j}\left(|E_{2,ij}|/\Delta x+|E_{1,ij}|/\Delta y\right)}.
\label{eq:gc-cfl}
\end{equation}
We use $C_\Sigma^{\mathrm{GC}}=0.95$.

\paragraph{Example 4.8 (Kelvin--Helmholtz instability)}

We consider the Kelvin--Helmholtz instability with the initial condition
\begin{equation}
 \rho_0(x,y)
 =\sin y+0.015\cos(x/2),
 \qquad
 (x,y)\in[0,4\pi]\times[0,2\pi].
 \label{eq:gc-init}
\end{equation}

\begin{figure}[t]
 \centering
 \includegraphics[width=0.94\linewidth]{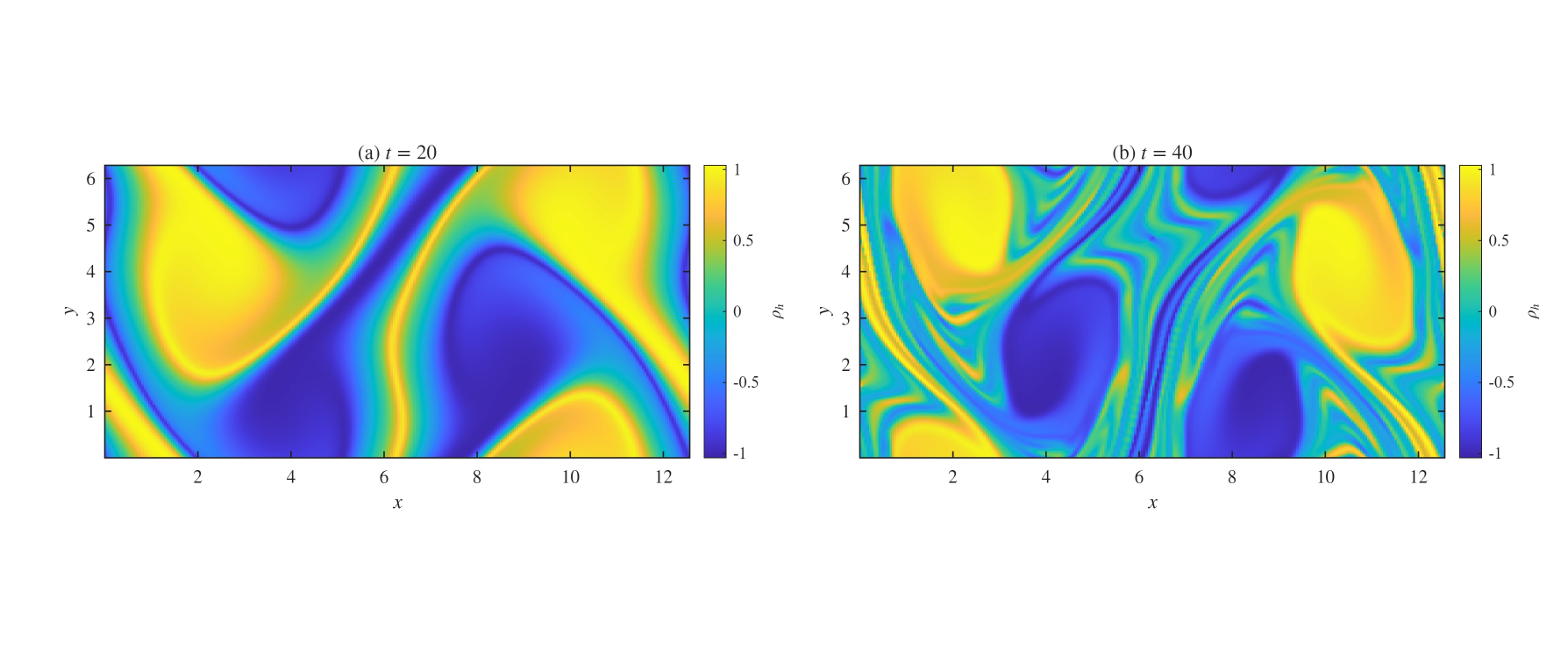}
 \caption{Numerical solutions of the guiding-center Kelvin--Helmholtz problem on a $256^2$ grid at $T=20$ and $40$. The target is $C_\Sigma^{\mathrm{GC}}=0.95$.}
 \label{fig:gc-morphology}
\end{figure}

\begin{figure}[t]
 \centering
 \includegraphics[width=0.90\linewidth]{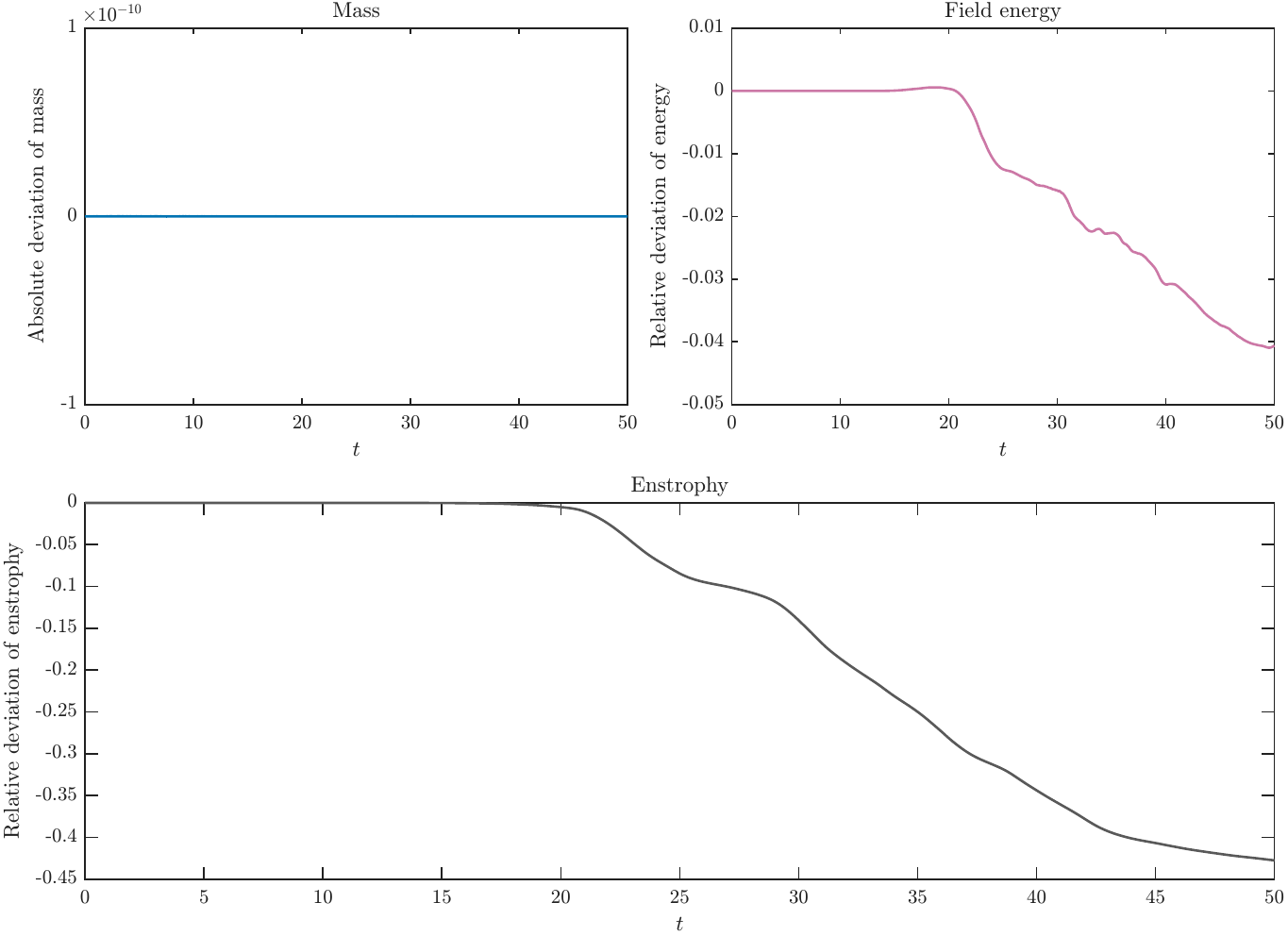}
 \caption{Absolute deviation of the mass and relative deviations of the field energy and enstrophy for the guiding-center Kelvin--Helmholtz problem on a $128^2$ grid through $T=50$. The target is $C_\Sigma^{\mathrm{GC}}=0.95$.}
 \label{fig:gc-diagnostics}
\end{figure}

Figure~\ref{fig:gc-morphology} shows the numerical solutions at $T=20$ and $40$ on a $256^2$ grid, and the results are comparable to those reported in \cite{FrenodHirstoagaLutzSonnendrucker2015,XiongRussoQiu2018,XiongRussoQiu2019}. Figure~\ref{fig:gc-diagnostics} shows the absolute deviation of the discrete mass and the relative deviations of the field energy and enstrophy on a $128^2$ grid through $T=50$. The diagnostic histories are comparable to those reported in \cite{XiongRussoQiu2019}.

\FloatBarrier
\subsubsection{Incompressible Euler equations}

We consider the two-dimensional incompressible Euler equations on the periodic domain $\Omega=[0,2\pi]^2$. In vorticity--streamfunction form, they are written as
\begin{equation}
 \omega_t+\nabla\cdot(\bm u\omega)=0,
 \qquad
 \Delta\psi=\omega,
 \qquad
 \bm u=(u,v)=(-\psi_y,\psi_x),
 \label{eq:euler-system}
\end{equation}
where $\omega(x,y,t)$ is the vorticity, $\psi(x,y,t)$ is the streamfunction, and $\bm u(x,y,t)$ is the velocity field. Since $\partial_xu+\partial_yv=0$, the velocity field is divergence free. This system has the same transport structure as the guiding-center model, with the opposite sign in the Poisson equation.

For sufficiently smooth periodic solutions, the mass, kinetic energy, and enstrophy should remain constant in time:
\begin{equation}
 \begin{aligned}
  M(t)
  &=\int_\Omega\omega(x,y,t)\,dx\,dy,\\
  \mathcal E(t)
  &=\int_\Omega|\bm u(x,y,t)|^2\,dx\,dy,\\
  \|\omega(t)\|_2^2
  &=\int_\Omega\omega(x,y,t)^2\,dx\,dy.
 \end{aligned}
 \label{eq:euler-invariants}
\end{equation}
For the vortex-patch and shear-flow problems considered below, $M(0)=0$, so mass conservation is measured by the absolute deviation, while relative deviations are used for the kinetic energy and enstrophy.

Given a target sum-CFL number $C_\Sigma^{\mathrm{IE}}$, the time step is selected as
\begin{equation}
 \Delta t
 =
 \frac{C_\Sigma^{\mathrm{IE}}}
 {\displaystyle
 \max_{i,j}
 \left(
 \frac{|u_{ij}|}{\Delta x}
 +\frac{|v_{ij}|}{\Delta y}
 \right)}.
 \label{eq:euler-cfl}
\end{equation}
Unless stated otherwise, we use $C_\Sigma^{\mathrm{IE}}=0.95$.

\paragraph{Example 4.9 (Stationary solution)}

We first consider the smooth initial vorticity
\begin{equation}
 \omega_0(x,y)=-2\sin x\sin y,
 \qquad
 \psi(x,y)=\sin x\sin y.
 \label{eq:euler-stationary}
\end{equation}

Here $\psi$ is the corresponding streamfunction, and the exact solution remains stationary. For the spatial study, the errors are measured at $T=1.2$ with the target step $\Delta t=0.5h^{3/2}$. Table~\ref{tab:euler-space} shows approximately fifth-order spatial convergence in all three norms. For the temporal study, the mesh is fixed at $256^2$, and CWENO5 is replaced by a ninth-order linear reconstruction while the BH6 conversion is retained to reduce the spatial error. Table~\ref{tab:euler-time} shows approximately fourth-order temporal convergence in all three norms.

\begin{table}[t]
\centering
\caption{Stationary incompressible Euler solution at $T=1.2$: spatial refinement with target $\Delta t=0.5h^{3/2}$.}
\label{tab:euler-space}
\scriptsize
\resizebox{\textwidth}{!}{%
\begin{tabular}{rrrrrrrrr}
\toprule
$N$ & $N_t$ & $\max C_\Sigma^{\mathrm{IE}}$
& $\|e\|_{1,h}$ & order
& $\|e\|_{2,h}$ & order
& $\|e\|_{\infty,h}$ & order\\
\midrule
32  & 28  & 0.2183 & 5.826e-04 & --    & 1.053e-04 & --    & 3.408e-05 & --\\
64  & 79  & 0.1547 & 1.647e-05 & 5.145 & 2.949e-06 & 5.159 & 9.032e-07 & 5.238\\
128 & 221 & 0.1106 & 4.033e-07 & 5.352 & 7.174e-08 & 5.361 & 2.129e-08 & 5.407\\
256 & 625 & 0.0782 & 9.432e-09 & 5.418 & 1.665e-09 & 5.429 & 4.681e-10 & 5.507\\
\bottomrule
\end{tabular}}
\end{table}

\begin{table}[t]
\centering
\caption{Stationary incompressible Euler solution at $T=1$: temporal refinement on a fixed $256^2$ grid. The orders are calculated using the actual time-step ratios.}
\label{tab:euler-time}
\scriptsize
\resizebox{\textwidth}{!}{%
\begin{tabular}{rrrrrrrr}
\toprule
$N_t$ & $\max C_\Sigma^{\mathrm{IE}}$
& $\|e\|_{1,h}$ & order
& $\|e\|_{2,h}$ & order
& $\|e\|_{\infty,h}$ & order\\
\midrule
43 & 0.947527 & 1.860e-08 & --     & 4.167e-09 & --     & 1.713e-09 & --\\
48 & 0.848826 & 1.197e-08 & 4.008 & 2.682e-09 & 4.006 & 1.102e-09 & 4.007\\
54 & 0.754512 & 7.465e-09 & 4.007 & 1.673e-09 & 4.005 & 6.876e-10 & 4.007\\
63 & 0.646725 & 4.027e-09 & 4.005 & 9.027e-10 & 4.004 & 3.710e-10 & 4.003\\
\bottomrule
\end{tabular}}
\end{table}

\paragraph{Example 4.10 (Vortex patch)}

We next consider the vortex-patch problem with the initial vorticity
\begin{equation}
 \omega_0(x,y)=
 \begin{cases}
  -1, & x\in[\pi/2,3\pi/2],\quad y\in[\pi/4,3\pi/4],\\
  1,  & x\in[\pi/2,3\pi/2],\quad y\in[5\pi/4,7\pi/4],\\
  0,  & \text{otherwise}.
 \end{cases}
 \label{eq:euler-patch}
\end{equation}

\begin{figure}[t]
 \centering
 \includegraphics[width=0.88\linewidth]{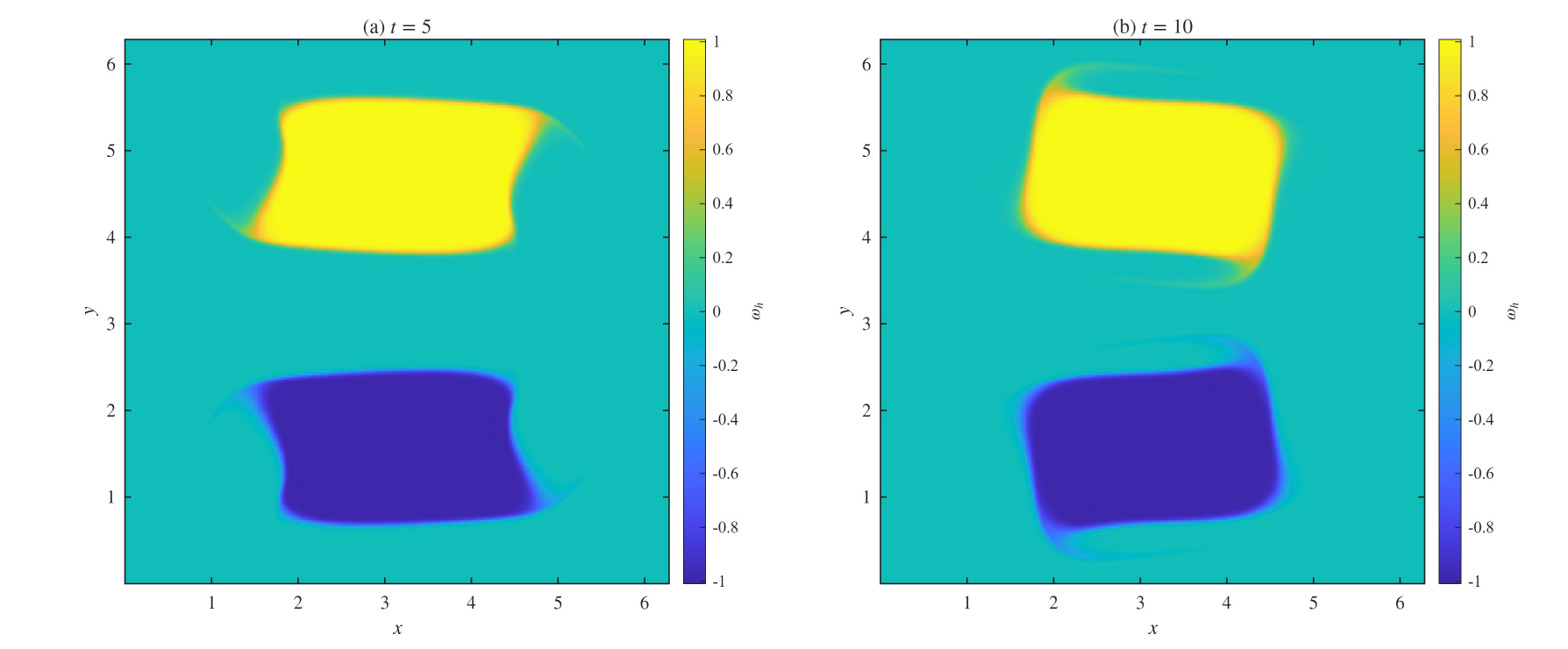}
 \caption{Numerical solutions of the vortex-patch problem on a $256^2$ grid at $T=5$ and $10$. The target is $C_\Sigma^{\mathrm{IE}}=0.95$.}
 \label{fig:euler-patch}
\end{figure}

\begin{figure}[t]
 \centering
 \includegraphics[width=0.96\linewidth]{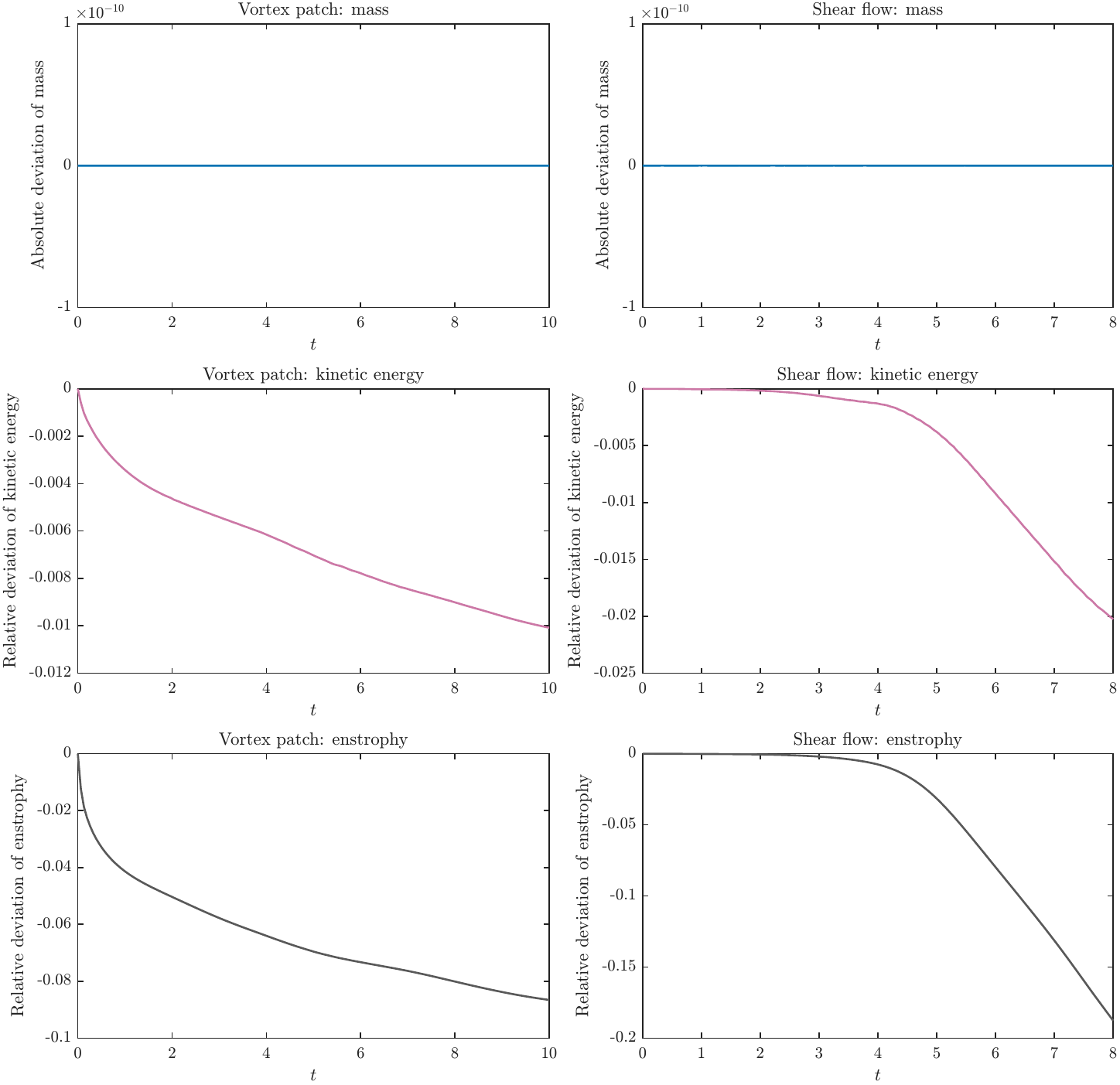}
 \caption{Absolute mass deviations and relative deviations of the kinetic energy and enstrophy for the vortex-patch problem through $T=10$ (left column) and the shear-flow problem through $T=8$ (right column) on $128^2$ grids. The target is $C_\Sigma^{\mathrm{IE}}=0.95$.}
 \label{fig:euler-diagnostics}
\end{figure}

Figure~\ref{fig:euler-patch} shows the numerical solutions at $T=5$ and $10$ on a $256^2$ grid. The results are comparable to those reported in \cite{QiuShu2011JCP,XiongRussoQiu2019,ZhengCaiQiuQiu2022}. The left column of Figure~\ref{fig:euler-diagnostics} shows the absolute deviation of the discrete mass and the relative deviations of the kinetic energy and enstrophy on a $128^2$ grid through $T=10$. The discrete mass is conserved to roundoff, and the energy and enstrophy histories are comparable to those reported in \cite{XiongRussoQiu2019,ZhengCaiQiuQiu2022}.

\paragraph{Example 4.11 (Shear flow)}

We finally consider the shear-flow problem. For $\delta=0.05$ and $r_0=\pi/15$, the initial vorticity is
\begin{equation}
 \omega_0(x,y)
 =
 \delta\cos x+
 \begin{cases}
  -\displaystyle\frac{1}{r_0}
  \operatorname{sech}^2\left(\frac{y-\pi/2}{r_0}\right),
  & 0\le y\le\pi,\\[2mm]
  \displaystyle\frac{1}{r_0}
  \operatorname{sech}^2\left(\frac{y-3\pi/2}{r_0}\right),
  & \pi<y\le2\pi.
 \end{cases}
 \label{eq:euler-shear}
\end{equation}

\begin{figure}[t]
 \centering
 \includegraphics[width=0.88\linewidth]{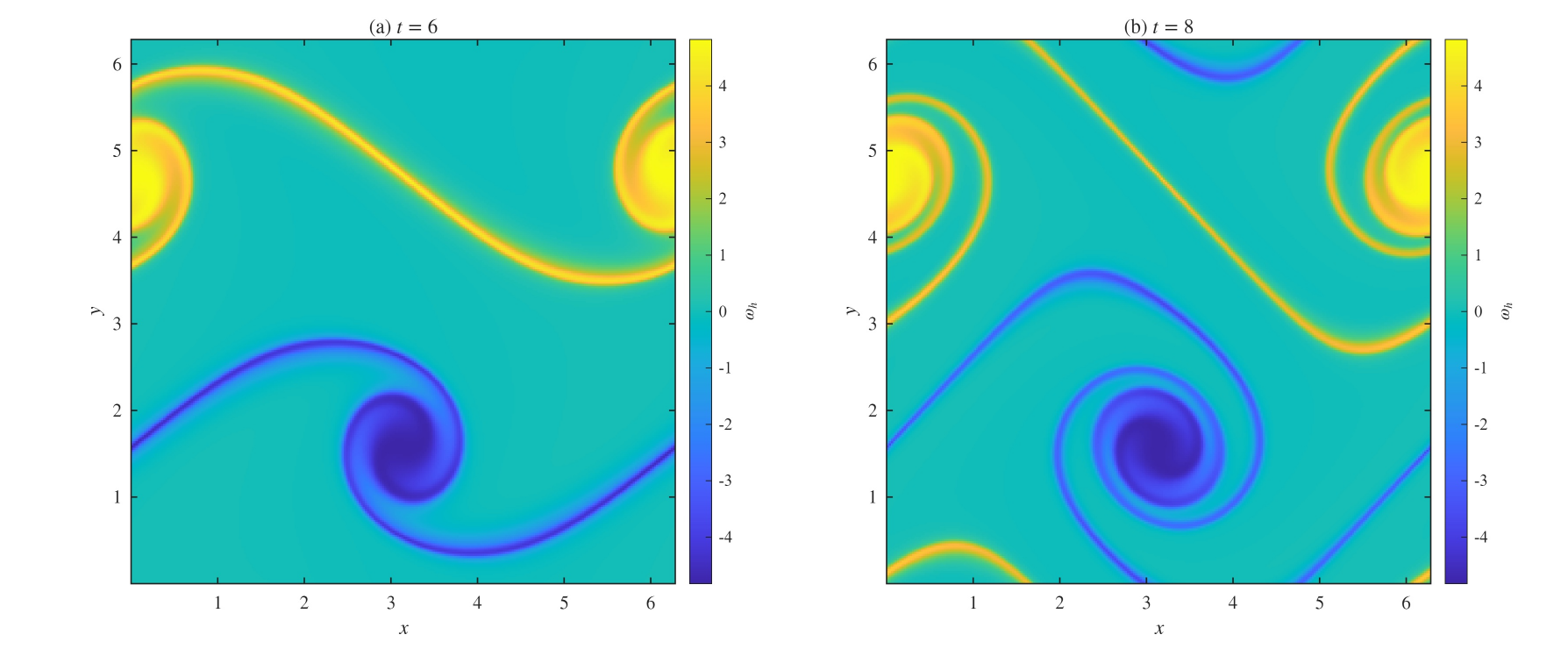}
 \caption{Numerical solutions of the shear-flow problem on a $256^2$ grid at $T=6$ and $8$. The target is $C_\Sigma^{\mathrm{IE}}=0.95$.}
 \label{fig:euler-shear}
\end{figure}

Figure~\ref{fig:euler-shear} shows the numerical solutions at $T=6$ and $8$ on a $256^2$ grid. The results are comparable to those reported in \cite{QiuShu2011JCP,XiongRussoQiu2019,ZhengCaiQiuQiu2022}. The right column of Figure~\ref{fig:euler-diagnostics} shows the absolute deviation of the discrete mass and the relative deviations of the kinetic energy and enstrophy on a $128^2$ grid through $T=8$. The discrete mass is conserved to roundoff, and the energy and enstrophy histories are comparable to those reported in \cite{XiongRussoQiu2019,ZhengCaiQiuQiu2022}.

\FloatBarrier

\section{Conclusion}
\label{sec:conclusion}

In this paper, we developed a high-order conservative non-splitting SL-FV method for two-dimensional divergence-free transport equations. The method uses backward characteristic tracing and CWENO reconstruction to evaluate pointwise fluxes at face centers, and the B--H conversion provides high-order face-averaged fluxes without constructing and integrating complete curved upstream cells. Conservation was proved, and conditions on the approximation orders were derived for temporal quadrature, characteristic tracing, spatial reconstruction, and point-to-face-average conversion. The influence of the B--H conversion on linear stability was examined by fully discrete Fourier analysis, and the corresponding stability region was computed numerically. The numerical results confirmed the predicted temporal and spatial orders, mass conservation, and shape preservation. Under the same numerical settings, the method produced smaller errors at a lower computational cost than the method of Zheng et al. Numerical examples for the Vlasov--Poisson system, the guiding-center Vlasov model, and the incompressible Euler equations further demonstrated its applicability to self-consistent kinetic and fluid systems. Future work will consider positivity-preserving extensions and three-dimensional problems.

\section*{Funding}
This work was supported by the National Key Research and Development Program of China [grant number 2022YFA1004400].

\section*{Declaration of competing interest}
The authors declare that they have no known competing financial interests or personal relationships that could have appeared to influence the work reported in this paper.

\section*{Data and code availability}
The MATLAB and Fortran source code and numerical results supporting this study are available in Mendeley Data \cite{Shen2026SLFVData}.

\section*{Declaration of generative AI and AI-assisted technologies in the manuscript preparation process}
During the preparation of this work, the authors used OpenAI Codex to assist with code editing, manuscript drafting, and language revision. After using this tool, the authors reviewed and edited the content as needed and take full responsibility for the content of the publication.

\bibliographystyle{elsarticle-num}
\bibliography{references}

\end{document}